\documentclass[11pt,dvipsnames,reqno,hypertexnames=false]{amsart}
\usepackage[T1]{fontenc}
\usepackage{a4wide}
\usepackage{yhmath,mathrsfs,amsthm,amsmath,amssymb,amsfonts,enumerate,appendix,mathtools,bm}
\usepackage{pdfpages}
\usepackage[mathscr]{euscript}
\usepackage{graphicx}
\usepackage[shortlabels]{enumitem}
\usepackage[english]{babel}
\allowdisplaybreaks
\usepackage[sort,numbers]{natbib}

\usepackage{hyperref}
\hypersetup{
    colorlinks=true,
    linkcolor=black,
    filecolor=black,
    urlcolor=black,
    citecolor=black,
    linktoc=page
}
\usepackage{orcidlink}
\usepackage{cleveref}
\usepackage[margin=0.90in,heightrounded]{geometry}
\usepackage{bigints}
\usepackage{url}
\usepackage{esint}
\usepackage{xcolor}
\theoremstyle{plain}
\newtheorem{theorem}{Theorem}[section]
\newtheorem{lemma}[theorem]{Lemma}
\newtheorem{proposition}[theorem]{Proposition}

\theoremstyle{definition}
\newtheorem{definition}[theorem]{Definition}

\theoremstyle{remark}
\newtheorem{remark}[theorem]{Remark}
\numberwithin{equation}{section}

\DeclarePairedDelimiter\norm{\lVert}{\rVert}
\makeatletter
\let\oldnorm\norm
\def\norm{\@ifstar{\oldnorm}{\oldnorm*}}
\makeatother

\DeclareMathOperator\supp{supp}

\newcommand{\R}{\mathbb R}
\newcommand{\N}{\mathcal N}
\newcommand{\Tail}{\operatorname{Tail}}
\newcommand{\osc}{\operatorname*{osc}}
\newcommand{\avgint}{\fint}
\newcommand{\cL}{\mathcal L}
\newcommand{\dd}{\,\mathrm d}
\newcommand{\M}{\mathcal M}

\newcommand{\Jp}{J_p}
\usepackage{xpatch}
\makeatletter
\xpatchcmd{\@tocline}
  {\hfil\hbox to\@pnumwidth{\@tocpagenum{#7}}\par}
  {\hfill\hbox to\@pnumwidth{\@tocpagenum{#7}}\par}
  {}{}
\def\l@subsection{\@tocline{2}{0pt}{2pc}{6pc}{}}
\def\l@subsubsection{\@tocline{3}{0pt}{8pc}{8pc}{}}
\makeatother
\def \tm {\textcolor{magenta}}

\title[Fractional Calder\'on-Zygmund estimates]
{\normalsize Calder\'on-Zygmund type estimates for
fractional $p$-Poisson equations in the subquadratic case}
\author[Sen and Sk]{Abhrojyoti Sen}
\address{Goethe-Universit\"{a}t Frankfurt, Institut f\"{u}r Mathematik, Robert-Mayer-Str. 10, D-60629 Frankfurt, Germany}
\email{sen@math.uni-frankfurt.de, senabhrojyoti2@gmail.com}

\author[]{Firoj Sk}
\address{Department of Mathematics, Indian Institute of Technology (IIT) Kharagpur, Kharagpur - 721302, West Bengal, India}
\email{firoj@maths.iitkgp.ac.in, firojmaciitk7@gmail.com}


\begin{document}
\begin{abstract}
We consider the fractional $p$-Poisson equations of the form
\begin{align*}
    (-\Delta)^s_{p,A}u=f \quad \text{in}\quad  \Omega \subset \R^n \quad (n\geq2)
\end{align*} with a large class of coefficients $A,$ possibly discontinuous, in the subquadratic range $1<p<2$, $0<s<1$, and $\Omega$ is a bounded open set. Under a small BMO assumption on the coefficients, we show
\begin{align*}
    f \in L^q_{\rm loc}(\Omega) \implies u \in W^{t, q^*}_{\mathrm{loc}}(\Omega) \quad \text{ for all }s\le t<\min\{sp/(p-1),1\},
\end{align*}
and admissible exponent pair $(q, q^*)$ specified in Theorem~\ref{thm:CZ}. The main ingredients of our proof are recent self-improving
estimates for the fractional $p$-Laplacian, subquadratic
comparison estimates, and a nonlocal Campanato type estimate
in terms of the modified nonlocal fractional sharp maximal function.
Our result extends the Calder\'on-Zygmund estimate of Diening and Nowak \cite{DN} to the subquadratic regime $1<p<2,$ thereby completing the theory below the gradient level, for all $p\in (1, \infty).$ 
\end{abstract}
\maketitle

\tableofcontents

\section{Introduction and main results}\label{sec:introduction}

In this paper, we establish the Sobolev regularity of weak solutions
to fractional $p$-Poisson equations with variable coefficients
in the subquadratic regime $1<p<2$. More precisely, we consider
\begin{equation}\label{eq:equation}
 (-\Delta)^s_{p,A}u=f\qquad\text{in }\Omega,
\end{equation}
where $\Omega\subset\R^n$ is a bounded open set,
$s\in(0,1)$, and the integrability assumptions on $f$
will be specified below. For $\Lambda\geq1$, we denote
by $\cL_0(\Lambda)$ the class of measurable coefficient
functions $A:\R^n\times\R^n\to\R$ satisfying
\begin{equation}\label{eq: conditions on A}
 \Lambda^{-1}\le A(x,y)\le\Lambda,
 \qquad A(x,y)=A(y,x)
 \quad\text{for almost all }x,y\in\R^n.
\end{equation}
%Throughout the paper, we assume that $A\in\cL_0(\Lambda)$.
%When the limit exists, the pointwise formula for the operator is
The operator in \eqref{eq:equation} is defined by
\[
 (-\Delta)^s_{p,A}u(x)
 :=\lim_{\varepsilon\to 0}
 \int_{\R^n\setminus B_{\varepsilon}(x)}
 A(x,y)\frac{|u(x)-u(y)|^{p-2}(u(x)-u(y))}{|x-y|^{n+sp}}\,\dd y,\quad x\in\R^n.
\]

Note that, for $A\equiv1$, the operator in \eqref{eq:equation} becomes the fractional $p$-Laplacian, the nonlinear counterpart of the fractional Laplacian. Our objective is to relate the integrability of $f$ to the fractional differentiability and integrability of $u$ under a small mean-oscillation assumption on the coefficient $A$.

Calder\'on--Zygmund estimates relate the integrability of the data to
the regularity of solutions. The classical linear theory goes back to
the work of Calder\'on and Zygmund on singular integrals~\cite{CZ52}.
For the $p$-Laplace equation
\[
 -\operatorname{div}(|\nabla u|^{p-2}\nabla u)
 =-\operatorname{div}(|F|^{p-2}F),
\]
Iwaniec~\cite{Iwa83} proved that $F\in L^q_{\mathrm{loc}}$ implies
$\nabla u\in L^q_{\mathrm{loc}}$ for $q>p$. DiBenedetto and
Manfredi~\cite{DM93} established the corresponding result for systems.
Caffarelli and Peral~\cite{CP98} introduced a perturbative approach
based on comparison with homogeneous equations with constant
coefficients and covering arguments. Equations of $p$-Laplace type
with discontinuous coefficients of small mean oscillation were
studied in~\cite{KZ99,BWZ07}, while parabolic systems were treated
in~\cite{AM07} using intrinsic scaling.
Another approach to Calder\'on--Zygmund estimates relies on
pointwise bounds in terms of linear and nonlinear
potentials~\cite{DM11,KM13} or sharp maximal
functions~\cite{KM12,DKS12,BCDKS18}. We refer to~\cite{KM14}
for a detailed survey.
Further developments include higher-order estimates~\cite{BDW20},
problems with measure data and limiting cases~\cite{Min07,AKM18},
and non-uniformly elliptic operators~\cite{CM16}.

In the nonlocal setting, the regularity theory allows for a gain
not only in integrability but also in fractional differentiability.
For linear nonlocal equations, Dong and Kim~\cite{DK12} obtained
$L^p$-estimates for a class of operators, while regularity in Bessel
potential and fractional Sobolev spaces was studied
in~\cite{Now20,Cozzi17}.
For equations with variable coefficients, Mengesha, Schikorra,
and Yeepo~\cite{MSY21} established Calder\'on--Zygmund type
estimates under a H\"older continuity assumption on the
coefficients by means of commutator estimates.
These results were extended to continuous coefficients
in~\cite{FMSY22}.
A substantial gain of differentiability for equations with VMO
coefficients was obtained by Nowak~\cite{Now23b,Now23a}.
This is in contrast to local elliptic equations, for which the
VMO assumption generally yields higher integrability but not
higher differentiability. In particular, \cite{Now23a} provides
$W^{t,q}_{\mathrm{loc}}$-estimates for every
$s\le t<\min\{2s,1\}$, with the gain of differentiability being
independent of the gain of integrability.
At the first-order level, Kuusi, Nowak, and Sire~\cite{KNS22}
established pointwise gradient potential estimates for linear
nonlocal equations. The corresponding gradient potential theory
was extended to a class of nonlinear nonlocal equations with
quadratic growth and order $2s>1$ by Diening, Kim, Lee, and
Nowak~\cite{DKLN25jems}, who obtained pointwise gradient
estimates in terms of Riesz potentials.

For nonlinear nonlocal equations of $p$-Laplace type, the basic
local regularity theory in the case $A\equiv1$ and $f\equiv0$
was developed by Di Castro, Kuusi, and
Palatucci~\cite{DKP14,DKP16}, who established local boundedness,
Harnack inequalities, and H\"older continuity.
An essential feature of these estimates is the contribution of
the values of the solution outside the domain through a
nonlocal tail.
Higher Sobolev differentiability in the superquadratic case
was subsequently obtained by Brasco and Lindgren~\cite{BL17}.
Higher H\"older regularity for the translation-invariant equation
was established by Brasco, Lindgren, and Schikorra~\cite{BLS18}
for $p\ge2$ and by Garain and Lindgren~\cite{GL}
for $1<p<2$.

For equations with measurable coefficients and measure data,
Kuusi, Mingione, and Sire~\cite{KMS15cmp} established pointwise
estimates in terms of Wolff potentials for $p>2-s/n$, yielding
higher integrability of solutions. The strongly singular case
$1<p\leq2-s/n$ was subsequently treated in~\cite{NOS}.
Under additional assumptions on the coefficients, one can also
obtain a gain of fractional differentiability.
For $p\ge2$, Byun and Kim~\cite{BK23} obtained
$W^{s+\sigma,q}_{\mathrm{loc}}$-estimates for
\[
 q\in(p,\infty),
 \qquad
 \sigma\in\left(0,\min\left\{\frac{s}{p-1},1-s\right\}\right).
\]
Their result concerns right-hand sides in divergence form and
kernel coefficients with small BMO seminorm near the diagonal.
Boundary regularity in Reifenberg flat domains was studied
in~\cite{BKS25}, which also includes Calder\'on-Zygmund
estimates for $p=2$.

A further question in the regularity theory of the fractional
$p$-Laplacian is whether solutions possess weak gradients and,
if so, how the integrability of the gradients depends on that
of the data.
B\"ogelein, Duzaar, Liao, Molica Bisci, and Servadei studied
higher regularity of homogeneous solutions
in~\cite{BDLMS25a,BDLMS25b}.
In particular, for $1<p\le2$ and every $s\in(0,1)$,
they proved that local solutions of the homogeneous fractional
$p$-Laplace equation possess a weak gradient belonging locally
to every finite Lebesgue space~\cite{BDLMS25b}.
For inhomogeneous equations, Diening, Kim, Lee, and
Nowak~\cite{DKLN25} obtained higher differentiability estimates.
In the subquadratic range, their results yield
$u\in W^{1,p}_{\mathrm{loc}}$ when $s>(p-1)/p$ and
$f\in L^{p/(p-1)}_{\mathrm{loc}}$.

Concerning the integrability of the gradient, a first-order
Calder\'on-Zygmund estimate for the fractional $p$-Laplacian
was obtained by B\"ogelein, Duzaar, Liao, and
Moring~\cite{BDLM}. More precisely, for $A\equiv1$ and
$s>(p-1)/p$, they proved that, for every $r>1$,
\[
 f\in L^{\frac{rp}{p-1}}_{\rm loc}(\Omega)
 \quad\Longrightarrow\quad
 \nabla u\in L^{rp}_{\rm loc}(\Omega).
\]
For equations with measure data, Li and Zhang~\cite{LZ26}
obtained gradient potential estimates under the assumptions
$n\ge2$, $p>2$, and $sp>p-1$.
More recently, B\"ogelein, Duzaar, Liao, and Moring
established sharp gradient integrability
in~\cite[Theorem~1.1]{BDLM26}.
They assume $p>1$, $sp>p-1$, and a H\"older condition
on the coefficients near the diagonal,
\[
 \sup_{x,y\in B_R(x_0)}|A(x,y)-A(x_0,x_0)|\le C R^\chi,
 \qquad \chi\in(0,1),
\]
for sufficiently small $R$, together with symmetry and
ellipticity. In our notation, their conclusion is
\begin{equation*}
 f\in L^q_{\mathrm{loc}}(\Omega)
 \quad\Longrightarrow\quad
 \nabla u\in
 L^{\frac{nq(p-1)}{n-[sp-(p-1)]q}}_{\mathrm{loc}}(\Omega),
\end{equation*}
provided that
\[
 \max\left\{1,\frac{np}{n(p-1)+p[sp-(p-1)]}\right\}
 <q<\frac{n}{sp-(p-1)}.
\]
The resulting gradient integrability exponent is greater
than $p$ and coincides with the exponent obtained formally
by setting $t=1$ in Theorem~\ref{thm:CZ} below.
In the common range of assumptions, their gradient regularity
implies the corresponding fractional Sobolev regularity by
Sobolev embedding.

In contrast to the first order theory, our concern here is
with the gain of fractional differentiability and
integrability under substantially weaker assumptions
on the coefficients, allowing in particular for
discontinuous kernels. Before stating our main results, we define the weak
solution and introduce the quantities needed to state 
our results.
\begin{definition}[Weak solutions]\label{def:weak-solutions}
Let $\Omega\subset\R^n$ be a bounded domain,
$s\in(0,1)$, $p\in(1,2)$ and $A\in\cL_0(\Lambda)$.
Set
\[
 p_s^*:=
 \begin{cases}
 \dfrac{np}{n-sp},&sp<n,\\[1mm]
 +\infty,&sp\ge n,
 \end{cases}
 \qquad
 (p_s^*)':=
 \begin{cases}
 \dfrac{np}{n(p-1)+sp},&sp<n,\\[1mm]
 1,&sp>n.
 \end{cases}
\]
Assume that $f\in L_{\rm loc}^{(p_s^*)'}(\Omega)$
if $sp\ne n$, while $f\in L_{\rm loc}^q(\Omega)$
for some $q>1$ if $sp=n$.
We say that
$u\in W^{s,p}(\Omega)\cap L^{p-1}_{sp}(\R^n)$
is a weak solution of \eqref{eq:equation} if
\[
\frac12\iint_{\R^n\times\R^n}
 A(x,y)
 \frac{|u(x)-u(y)|^{p-2}(u(x)-u(y))
 (\varphi(x)-\varphi(y))}
 {|x-y|^{n+sp}}\,\dd y\,\dd x
 =\int_\Omega f\varphi\,\dd x,
\]
for every $\varphi\in W^{s,p}(\R^n)$ with
$\supp\varphi\Subset\Omega$.
\end{definition}
\begin{remark}
Since the test functions are compactly supported in
$\Omega$, the weak formulation is also meaningful under
the weaker assumption
\[
 u\in W^{s,p}_{\rm loc}(\Omega)
 \cap L^{p-1}_{sp}(\R^n).
\]
However, throughout this work, we assume that
$u\in W^{s,p}(\Omega)\cap L^{p-1}_{sp}(\R^n)$. In fact, all the results of this paper
remain valid under this weaker assumption.
\end{remark}
\noindent To deal with the far field contribution, for $x_0\in\R^n$ and $R>0,$ we define the tail term
\[
 \Tail(u;x_0,R):=
 \left(R^{sp}\int_{\R^n\setminus B_R(x_0)}
 \frac{|u(y)|^{p-1}}{|x_0-y|^{n+sp}}\,\dd y\right)^{1/(p-1)},
\]
and also define the nonlocal excess as follows.

For $s\in(0,1)$ and $p>1$, we define the tail space
\[
 L^{p-1}_{sp}(\R^n)
 :=
 \left\{
 u\in L^{1}_{\mathrm{loc}}(\R^n):
 \int_{\R^n}
 \frac{|u(x)|^{p-1}}{(1+|x|)^{n+sp}}\,\dd x<\infty
 \right\}.
\]

\begin{definition}[Nonlocal excess functional]\label{def:excess}
Given $x_0\in\R^n$, $R>0$ and $u\in  L^{p-1}_{sp}(\R^n)$, we define
\begin{equation*}
 E(u;x_0,R):=
 \left(\avgint_{B_R(x_0)}|u-(u)_{B_R(x_0)}|^{p-1}\,\dd x\right)^{1/(p-1)}
 +\Tail\bigl(u-(u)_{B_R(x_0)};x_0,R\bigr).
\end{equation*}

For $u\in L^{p-1}_{sp}(\R^n)$, we also define the modified excess
\[
 \widetilde E(u;x_0,R):=
 \inf_{c\in\R}\left[
 \left(\avgint_{B_R(x_0)}|u-c|^{p-1}\,\dd x\right)^{1/(p-1)}
 +\Tail(u-c;x_0,R)\right].
\]
Here $E$ is the mean-centered excess, and $\widetilde E$ is the excess
 obtained by minimizing over constants. See Remark~\ref{rem:modified-excess}
 for their properties.
\end{definition}

The coefficient assumption below measures the mean oscillation on products of concentric balls. It allows discontinuous kernels and, in particular, includes VMO coefficients after restricting to sufficiently small scales.

\begin{definition}[Small BMO and VMO coefficients]\label{def:bmo-vmo}
Let $\delta>0$, $\Lambda\ge1$ and $A\in\cL_0(\Lambda)$. For $R>0$ and $x_0\in\R^n$, we say that $A$ is $\delta$-vanishing in $B_R(x_0)$ if
\[
 \sup_{0<r\le R}
 \avgint_{B_r(x_0)}\avgint_{B_r(x_0)}
 |A(x,y)-(A)_{r,x_0}|\,\dd y\dd x\le\delta,
\]
where
\[
 (A)_{r,x_0}:=\avgint_{B_r(x_0)}\avgint_{B_r(x_0)}A(x,y)\,\dd y\dd x.
\]
For $R_0>0$, we say that $A$ is $(\delta,R_0)$-BMO in a domain $\Omega$ if for any $x_0\in\Omega$ and any $R\in(0,R_0]$ with $B_R(x_0)\subset\Omega$, $A$ is $\delta$-vanishing in $B_R(x_0)$. We say that $A$ is VMO in $\Omega$ if for every $\delta>0$ there exists $R_0>0$ such that $A$ is $(\delta,R_0)$-BMO in $\Omega$.
\end{definition}
Among the existing results for equations with variable coefficients,
the one most closely related to our work is the fractional
Calder\'on--Zygmund estimate of Diening and Nowak~\cite{DN}.
For $p\ge2$, they established quantitative Sobolev regularity
estimates under a small-BMO assumption on the coefficients,
with differentiability orders
\[
 s\le t<\min\left\{\frac{sp}{p-1},1\right\}
\]
and a corresponding gain in integrability determined by the
fractional scaling. Their approach relies on pointwise estimates
for nonlocal fractional sharp maximal functions.
Our aim is to extend their result to the subquadratic range
$1<p<2$ under the same assumption on the coefficients.

While the results of \cite{BDLM,BDLM26} discussed above
concern regularity at the gradient level, we investigate
fractional differentiability under a small-BMO assumption,
which allows for discontinuous coefficients.
In particular, our result also covers the range $sp\le p-1$,
and the admissible range of the data integrability exponent
in \eqref{eq:cz-q-range} is determined by the fractional
scaling and the requirement $q^*>1$.

Our main result is the following.
\begin{theorem}[Fractional Calder\'on-Zygmund estimate]\label{thm:CZ}
Let $n\ge2$ and $\Omega\subset\R^n$ be a bounded domain, $s\in(0,1)$, $p\in(1,2)$, $R_0>0$ and $\Lambda\ge1$. In addition, let $f$ be as in Definition~\ref{def:weak-solutions} and fix some
\begin{equation*}
 t\in\left[s,\min\left\{\frac{sp}{p-1},1\right\}\right).
 \label{eq:cz-t-range}
\end{equation*}
Set
\[
 \beta_t:=sp-t(p-1)>0.
\]
There exists some small $\delta=\delta(n,s,p,\Lambda,t)>0$ such that if $A\in\cL_0(\Lambda)$ is $(\delta,R_0)$-BMO in $\Omega$, then for any weak solution $u\in W^{s,p}(\Omega)\cap L^{p-1}_{sp}(\R^n)$ of \eqref{eq:equation}, any
\begin{equation}
 q\in\left(
 \max\left\{1,\frac{n}{n(p-1)+\beta_t}\right\},
 \frac{n}{\beta_t}
 \right)
 \label{eq:cz-q-range}
\end{equation}
and
\[
 q^*:=\frac{nq(p-1)}{n-\beta_t q},
\]
we have the implication
\begin{equation}
 f\in L_{\rm loc}^q(\Omega)\quad\Longrightarrow\quad u\in W^{t,q^*}_{\mathrm{loc}}(\Omega).
 \label{eq:cz-implication}
\end{equation}
Moreover, for any $R>0$ and $x_0\in\Omega$ such that $B_R(x_0)\subset\Omega$, we have
\begin{equation}
 [u]_{W^{t,q^*}(B_{R/2}(x_0))}
 \le C\left(
 R^{n/q^*-t}\widetilde E(u;x_0,R)
 +\|f\|_{L^q(B_R(x_0))}^{1/(p-1)}
 \right),
 \label{eq:cz-estimate}
\end{equation}
where $C$ depends only on $n,s,p,\Lambda,t,q,R_0$ and $\max\{\operatorname{diam}(\Omega),1\}$.
\end{theorem}

The exponents in Theorem~\ref{thm:CZ} satisfy the scaling identity
\[
 t-\frac{n}{q^*}=\frac{sp-n/q}{p-1}.
\]
Under the standing restriction $q>1$, the additional lower bound
$q>n/[n(p-1)+\beta_t]$ in \eqref{eq:cz-q-range} is precisely the condition $q^*>1$. This condition is automatic for $p\ge2$, but it is relevant in the singular range. The upper bound $q<n/\beta_t$ ensures that $q^*$ is finite. In particular, Theorem~\ref{thm:CZ} applies to VMO coefficients for each fixed admissible $t$, by choosing the scale $R_0$ according to Definition~\ref{def:bmo-vmo}.

Although our proof follows the general strategy of
\cite{DN}, the extension to the subquadratic regime
requires new comparison estimates and a different
approach to the sharp maximal function estimates. First, freezing the coefficient requires a gain of integrability for homogeneous solutions with measurable kernels. We use the recent self-improving estimate of Lee and Song \cite[Theorem~1.2]{LS}, which provides a simultaneous gain of fractional differentiability and integrability; its application is recorded in Proposition~\ref{prop:self-improve}. This result belongs to the nonlocal self-improvement theory developed in \cite{KMS15,Sch16}. The additional integrability allows the small mean oscillation of $A$ to enter the comparison estimate as a small factor.

A further difficulty arises from the fact that the equivalence
between the excess functionals $E$ and $\widetilde E$ observed
in \cite[Remark~2.10]{DN} for $p\geq 2$ no longer holds in the
subquadratic range; see Remark~\ref{rem:modified-excess} and
the discussion in \cite{NOS}. We therefore work with the
modified excess $\widetilde E$. Combining the comparison
estimates with coefficient freezing and the H\"older estimates
from \cite{GL}, we obtain a decay estimate for $\widetilde E$.
However, since $p-1<1$, we can no longer use the direct
comparison between the classical and nonlocal fractional
sharp maximal functions as in \cite{DN}. To overcome this
difficulty, we establish a nonlocal Campanato type estimate
in Lemma~\ref{lem:modified-to-classical-sharp}. This estimate,
together with Lemma~\ref{lem: required lemma}, enables us
to derive the desired fractional Sobolev regularity.
Finally, since $\widetilde E\leq E$, our regularity estimates
also hold with the excess $E$.

The same pointwise estimates also yield fine H\"older regularity. More precisely, Theorem~\ref{thm:Holder} below shows that, for
\[
 0<\alpha<\min\left\{\frac{sp}{p-1},1\right\},
\]
and a corresponding small-BMO threshold, one has
\[
 f\in L_{\rm loc}^{\frac{n}{sp-\alpha(p-1)},\infty}(\Omega)
 \quad\Longrightarrow\quad
 u\in C^\alpha_{\mathrm{loc}}(\Omega),
\]
with a quantitative local estimate. Here $L^{a,\infty}$ denotes the weak Lebesgue space, see below for the definition of it. This conclusion follows directly from the pointwise control of oscillations and the endpoint bound for the fractional maximal operator.

The paper is organized as follows. Section~\ref{sec:preliminaries} collects the function space estimates and preliminary regularity results. Section~\ref{sec:comparison} establishes the comparison estimates, and Section~\ref{sec:sharp-maximal} derives excess decay and bounds for the modified sharp maximal function. Theorem~\ref{thm:CZ} is proved in Section~\ref{sec:proof-cz}. Section~\ref{sec:holder} is devoted to the H\"older estimate.

\section{Preliminaries}\label{sec:preliminaries}
%\thispagestyle{fancy}

%\subsection{Notation}\label{sec:notation}
%Throughout the paper, $C$ denotes a positive constant
%whose value may change from one occurrence to another.
%Its dependence on the relevant parameters will be
%specified in the statements of the results.
%We write
%\[
%B_r(x_0):=\{x\in\R^n:|x-x_0|<r\}.
%\]
%to denote the open euclidean ball with center $x_0\in\R^n$ and radius $r>0$.
%Furthermore, if $E\subset\R^n$ is measurable, then by $|E|$ we denote the $n$-dimensional Lebesgue measure of $E$. If $0<|E|<\infty$, then for any $u\in L^1(E)$ we define
%\[
% (u)_E:=\avgint_Eu(x)\,\dd x=\frac1{|E|}\int_Eu(x)\,\dd x.
%\]
\subsection{Notation}\label{sec:notation}
First, we fix some notation.
Throughout the paper, $C$ denotes a positive constant
whose value may change from one occurrence to another.
Unless otherwise specified, its dependence is restricted
to the parameters indicated in the statement under
consideration.

For $x_0\in\R^n$ and $r>0$, we write
\[
B_r(x_0):=\{x\in\R^n:|x-x_0|<r\}.
\]
Whenever the centre is clear from the context, we simply
write $B_r$ instead of $B_r(x_0)$.
For two open sets $\Omega'$ and $\Omega$, we write
$\Omega'\Subset\Omega$ if $\overline{\Omega'}$
is a compact subset of $\Omega$.

Given a measurable set $E\subset\R^n$, we denote its
Lebesgue measure by $|E|$. If $0<|E|<\infty$ and
$u\in L^1(E)$, we set
\[
(u)_E:=\avgint_E u(x)\,\dd x
=\frac{1}{|E|}\int_E u(x)\,\dd x.
\]
For a measurable function $u$, we define its essential
oscillation over $E$ by
\[
\operatorname{osc}_E u
:=
\operatorname*{ess\,sup}_E u
-\operatorname*{ess\,inf}_E u.
\]
For $\alpha\in(0,1]$, the H\"older seminorm is given by
\[
[u]_{C^\alpha(E)}
:=
\sup_{\substack{x,y\in E\\x\neq y}}
\frac{|u(x)-u(y)|}{|x-y|^\alpha}.
\]

For $p>1$, we use the notation $J_p(t):=|t|^{p-2}t,\,\,\,\text{for } t\in\R,$ with $J_p(0)=0$. We denote the positive and negative
parts of a function $u$ by
\[
u_+:=\max\{u,0\},\qquad
u_-:=\max\{-u,0\}.
\]
Finally, for $x_0\in\R^n$ and $\rho>0$, we write
\[
 B_\rho(x_0):=\{x\in\R^n:|x-x_0|<\rho\}.
\]
We simply write $B_\rho$ instead of $B_\rho(x_0)$  whenever it is either
the origin or clear from the context.
% Finally, for $h\in\R^n$, we write
% \[
% \Delta_h u(x):=u(x+h)-u(x).
% \]
\subsection{Function spaces and auxiliary results}\label{sec:function-spaces}
For an open set $\Omega\subset\R^n$, $s\in(0,1)$ and
$p\in[1,\infty)$, we denote by $W^{s,p}(\Omega)$ the
space of functions $u\in L^p(\Omega)$ for which the
Gagliardo seminorm
\[
[u]_{W^{s,p}(\Omega)}
:=
\left(
\int_\Omega\int_\Omega
\frac{|u(x)-u(y)|^p}{|x-y|^{n+sp}}
\,\dd y\dd x
\right)^{1/p}
\]
is finite. We equip this space with the norm
\[
\|u\|_{W^{s,p}(\Omega)}
:=
\left(
\|u\|_{L^p(\Omega)}^p
+[u]_{W^{s,p}(\Omega)}^p
\right)^{1/p}.
\]
The corresponding local space $W^{s,p}_{\mathrm{loc}}(\Omega)$
consists of all functions belonging to $W^{s,p}(\Omega')$
for every domain $\Omega'\Subset\Omega$.
We also use the space
\[
W^{s,p}_0(\Omega)
:=
\{u\in W^{s,p}(\R^n):u=0
\text{ a.e. in }\R^n\setminus\Omega\}.
\]
\begin{definition}\label{def:fractional-maximal}
Let $x_0\in\R^n$. Given $g\in L^1_{\mathrm{loc}}(\R^n)$, we define the fractional maximal function of order $\beta\in[0,n]$ by
\begin{equation*}
 \M_\beta(g)(x_0):=\sup_{r>0}r^\beta\avgint_{B_r(x_0)}|g|\,\dd x.
 \label{eq:fractional-maximal}
\end{equation*}
Moreover, given $R>0$ and $g\in L^1(B_R(x_0))$, we also consider the localized fractional maximal function of order $\beta\in[0,n]$ by
\begin{equation*}
 \M_{R,\beta}(g)(x_0):=\sup_{0<r\le R}r^\beta\avgint_{B_r(x_0)}|g|\,\dd x.
 \label{eq:local-fractional-maximal}
\end{equation*}
\end{definition}

We recall the strong-type estimate for the fractional
maximal operator in $L^q$ spaces.

\begin{proposition}\label{prop:fractional-maximal}
Let $\beta\in[0,n)$, $q>1$ with $\beta q<n$, and $g\in L^q(\R^n)$. Then we have the estimate
\[
 \|\M_\beta(g)\|_{L^{\frac{nq}{n-\beta q}}(\R^n)}\le C\|g\|_{L^q(\R^n)},
\]
where $C$ depends only on $n,\beta,q$.
\end{proposition}

The endpoint estimate for $\mathcal M_\beta$ is
formulated in terms of weak Lebesgue spaces.
\begin{definition}\label{def:marcinkiewicz}
For $q\in[1,\infty)$, the Marcinkiewicz space
$L^{q,\infty}(\Omega)$ consists of measurable functions
$f:\Omega\to\R$ satisfying
\[
\|f\|_{L^{q,\infty}(\Omega)}
:=
\sup_{\lambda>0}\lambda
|\{x\in\Omega:|f(x)|>\lambda\}|^{1/q}
<\infty
\]
and the local Marcinkiewicz space $L_{\rm loc}^{q,\infty}(\Omega)$ consists of all functions belonging to $L^{q,\infty}(\Omega^{\prime})$ for every $\Omega^{\prime}\Subset\Omega.$
\end{definition}

By Chebychev's inequality, for any $q\in[1,\infty)$ we clearly have the continuous embedding $L^q(\Omega)\hookrightarrow L^{q,\infty}(\Omega)$. The well-known endpoint mapping property of $\M_\beta$ is given as follows.

\begin{proposition}\label{prop:maximal-endpoint}
Let $\beta\in(0,n)$ and $g\in L^{n/\beta,\infty}(\R^n)$. Then we have the estimate
\begin{equation}
 \sup_{x_0\in\R^n}\M_\beta(g)(x_0)\le C\|g\|_{L^{n/\beta,\infty}(\R^n)},
 \label{eq:maximal-endpoint}
\end{equation}
where $C$ depends only on $n,\beta$.
\end{proposition}

% \begin{proof}
% If $g\equiv0$ a.e. in $\R^n$, then \eqref{eq:maximal-endpoint} is trivially satisfied. Otherwise set
% $\widetilde g:=g/\|g\|_{L^{n/\beta,\infty}(\R^n)}$. Fix $x_0\in\R^n$ and denote by $\omega_n$ the Lebesgue measure of the unit ball. Using Cavalieri's principle, for any $r>0$ we estimate
% \begin{align*}
%  r^\beta\avgint_{B_r(x_0)}|\widetilde g|\,\dd x
%  &=r^\beta |B_r|^{-1}\int_0^\infty
%  |\{x\in B_r(x_0):|\widetilde g(x)|>\lambda\}|\,\dd\lambda\\
%  &\le r^\beta\int_0^{r^{-\beta}}\dd\lambda
%  +\omega_n^{-1}r^{\beta-n}\int_{r^{-\beta}}^\infty\lambda^{-n/\beta}\,\dd\lambda\\
%  &=1+\frac{\beta}{\omega_n(n-\beta)},
% \end{align*}
% which after rescaling yields the desired estimate.
% \end{proof}

Fractional sharp maximal functions will be used
to quantify the decay of mean oscillations.

\begin{definition}[Fractional sharp maximal function]\label{defn:sharp maximal function}
For $R>0$, $x_0\in\R^n$, $\beta\in[0,1]$ and
$g\in L^1(B_R(x_0))$, we set
\[
\mathcal M^\#_{R,\beta}(g)(x_0)
:=
\sup_{0<r\leq R}r^{-\beta}
\avgint_{B_r(x_0)}
|g-(g)_{B_r(x_0)}|\,\dd x.
\]
\end{definition}
The following estimate is the standard pointwise consequence of the fractional sharp maximal function.

\begin{proposition}\label{prop:sharp-pointwise}
Let $R>0$ and $g\in L^1(B_{2R})$. Then for any $\beta\in(0,1]$ and Lebesgue points $x,y\in B_{R/4}$, we have
\[
 |g(x)-g(y)|\le \frac C\beta\bigl[\M^\#_{R,\beta}(g)(x)+\M^\#_{R,\beta}(g)(y)\bigr]|x-y|^\beta,
\]
where $C$ depends only on $n$.
\end{proposition}

\begin{lemma}\label{lem: required lemma}
Let $1<\widetilde q<q<\infty$ and
$s,\widetilde s\in(0,1)$ satisfy
\begin{equation}\label{eq:two-step-balance copy}
 s-\frac nq=\widetilde s-\frac n{\widetilde q}.
\end{equation}
Let $v\in L^1_{\rm loc}(\mathbb{R}^n)$ and $H\in L^{\widetilde q}(\R^n)$, with $H\ge0$. Suppose $v, H$ satisfies the following inequality outside of a set of measure zero:
\begin{equation}\label{eq:two-step-global-pointwise copy}
 |v(x)-v(y)|
 \le |x-y|^{\widetilde s}\bigl(H(x)+H(y)\bigr). 
 %\text{\tr{(H should not be arbitrary, it should depends on v)}}.
\end{equation}
Then, there is a constant $C=C(n,s,\widetilde{s}, q)>0$ such that
\begin{align}\label{eq:sharp-global-B}
[v]_{W^{s,q}(\R^n)}\le C||H||_{L^{\widetilde{q}}(\R^n)}.
\end{align}
\end{lemma}
\begin{remark}
The pointwise inequality \eqref{eq:two-step-global-pointwise copy} is the fractional Haj\l asz condition; see \cite[Definition~1.1]{KYZ}. The estimate \eqref{eq:sharp-global-B} also follows from the characterization of Triebel--Lizorkin spaces in \cite[Theorem~3.2(i) and Remark~3.3(ii)]{KYZ} and the Jawerth embedding \cite[Theorem~2.1(iii)]{Jawerth}.

For completeness, we provide a direct proof based on the symmetry of the fractional Sobolev seminorm. We split the double integral at a radius depending on $H(x)$ and its $L^{\widetilde q}$-norm, using the balance condition \eqref{eq:two-step-balance copy}.
For nearby points, we use the pointwise inequality, while for the far away points, we compare the averages of $v$ over balls of increasing radii.
\end{remark}
\begin{proof}
From the relation \eqref{eq:two-step-balance copy}, we have
\[
\widetilde s-s
=n\left(\frac1{\widetilde q}-\frac1q\right)>0.
\]
Set $K:=\|H\|_{L^{\widetilde q}(\R^n)}$.
If $K=0$, then the assumed pointwise inequality implies
that $v$ is constant a.e., and the result follows
immediately. Hence, assume that $K>0$. By symmetry of the fraction Sobolev seminorm, we have
\[
[v]_{W^{s,q}(\R^n)}^q
\leq 2\int_{\R^n}\int_{\{y\in\R^n:H(y)\leq H(x)\}}
\frac{|v(x)-v(y)|^q}{|x-y|^{n+sq}}
\,\dd y\,\dd x.
\]
For a.e. $x\in\R^n$ with $0<H(x)<\infty$, set $R:=\left(\frac{K}{H(x)}\right)^{\widetilde q/n}.$
In particular, we have
\begin{equation}\label{eq:hajlasz-radius}
H(x)=KR^{-n/\widetilde q}.
\end{equation}
We note that, when $H(x)=0,$ by $H(y)\leq H(x)=0$ and \eqref{eq:two-step-global-pointwise copy},  we have $v(x)=v(y)$. Thus, it is enough to consider $x\in\R^n$ with $H(x)>0$.

\medskip
\noindent
\textbf{Step 1.}
For a.e. $y\in\R^n$ with $H(y)\leq H(x)$, we have
\[
|v(x)-v(y)|
\leq 2|x-y|^{\widetilde s}H(x).
\]
Therefore,
\[
\begin{aligned}
\int_{B_R(x)\cap\{H(y)\leq H(x)\}}
\frac{|v(x)-v(y)|^q}{|x-y|^{n+sq}}\,\dd y
&\leq CH(x)^q\int_{B_R(x)}
\frac{\dd y}{|x-y|^{n-(\widetilde s-s)q}}\\
&\leq CH(x)^q R^{(\widetilde s-s)q}\\
&=CK^{q-\widetilde q}H(x)^{\widetilde q},
\end{aligned}
\]
where in the last equality we used the choice of $R$
and the identity
$(\widetilde s-s)q=n(q-\widetilde q)/\widetilde q$.
Consequently,
\begin{equation}\label{eq:hajlasz-small-distances}
\int_{\mathbb{R}^n}\int_{B_R(x)\cap\{H(y)\leq H(x)\}}
\frac{|v(x)-v(y)|^q}{|x-y|^{n+sq}}\,\dd y\dd x
\leq CK^{q}.
\end{equation}

\medskip
\noindent
\textbf{Step 2.}
Using \eqref{eq:two-step-global-pointwise copy}, we first observe that, 
% by H\"older's inequality,
% for any $z\in\R^n$ and $\rho>0$, we have
% \begin{equation}\label{eq:hajlasz-average-H}
% \fint_{B_\rho(z)}H(\xi)\,\dd\xi
% \leq CK\rho^{-n/\widetilde q}.
% \end{equation}
% Averaging the assumed pointwise inequality over
% $B_R(x)$ and using \eqref{eq:hajlasz-radius}
% and \eqref{eq:hajlasz-average-H}, we obtain
\[
\begin{aligned}
|v(x)-(v)_{B_R(x)}|
\leq \fint_{B_R(x)}|v(x)-v(\xi)|\,\dd\xi
&\leq R^{\widetilde s}
\left(H(x)+\fint_{B_R(x)}H(\xi)\,\dd\xi\right)\leq CKR^{\widetilde s-n/\widetilde q}.
\end{aligned}
\]
Similarly, for a.e. $y\in\R^n$ with $H(y)\leq H(x)$,
we have
\[
\begin{aligned}
|v(y)-(v)_{B_R(y)}|
\leq R^{\widetilde s}
\left(H(y)+\fint_{B_R(y)}H(\xi)\,\dd\xi\right)
\leq CKR^{\widetilde s-n/\widetilde q}.
\end{aligned}
\]
Thus,
\begin{equation}\label{eq:hajlasz-point-average}
|v(x)-(v)_{B_R(x)}|+|v(y)-(v)_{B_R(y)}|
\leq CKR^{\widetilde s-n/\widetilde q}.
\end{equation}
Next, for any $z\in\R^n$ and $\rho>0$, we further have
\[
\begin{aligned}
|(v)_{B_\rho(z)}-(v)_{B_{2\rho}(z)}|
\leq \fint_{B_\rho(z)}\fint_{B_{2\rho}(z)}
|v(\xi)-v(\zeta)|\,\dd\zeta\,\dd\xi
&\leq C\rho^{\widetilde s}
\left(\fint_{B_\rho(z)}H(\xi)\,\dd\xi
+\fint_{B_{2\rho}(z)}H(\zeta)\,\dd\zeta\right)\\
&\leq CK\rho^{\widetilde s-n/\widetilde q}.
\end{aligned}
\]
Now, for $|x-y|>R$, choose $N\in\mathbb N$ such that $2^{N-1}R<|x-y|\leq 2^NR$, and using the above estimate, we have
\[
\begin{aligned}
|(v)_{B_R(x)}-(v)_{B_{2^NR}(x)}|
\leq \sum_{i=0}^{N-1}
|(v)_{B_{2^iR}(x)}-(v)_{B_{2^{i+1}R}(x)}|
\leq CK\sum_{i=0}^{N-1}
(2^iR)^{\widetilde s-n/\widetilde q}.
\end{aligned}
\]
The same estimate holds when we replace $x$ by $y$.
Moreover, since $|x-y|\leq 2^NR$, for
$\xi\in B_{2^NR}(x)$ and $\zeta\in B_{2^NR}(y)$,
we have $|\xi-\zeta|\leq 3\cdot 2^NR$.
Thus, we get
\[
\begin{aligned}
|(v)_{B_{2^NR}(x)}-(v)_{B_{2^NR}(y)}|
&\leq \fint_{B_{2^NR}(x)}
\fint_{B_{2^NR}(y)}
|v(\xi)-v(\zeta)|\,\dd\zeta\,\dd\xi\\
&\quad\leq C(2^NR)^{\widetilde s}
\left(\fint_{B_{2^NR}(x)}H(\xi)\,\dd\xi
+\fint_{B_{2^NR}(y)}H(\zeta)\,\dd\zeta\right)\leq CK(2^NR)^{\widetilde s-n/\widetilde q}.
\end{aligned}
\]
Combining the above estimates with
\eqref{eq:hajlasz-point-average}, we arrive at
\begin{align}\label{eq:hajlasz-large-increments}
|v(x)-v(y)|&\leq |v(x)-(v)_{B_R(x)}|+|(v)_{B_{R}(x)}-(v)_{B_{R}(y)}|+|(v)_{B_{R}(y)}-v(y)| \nonumber\\
&\leq |v(x)-(v)_{B_R(x)}|+\sum_{i=0}^{N-1}|(v)_{B_{2^iR}(x)}-(v)_{B_{2^{i+1}R}(y)}|+|(v)_{B_{R}(y)}-v(y)|\nonumber \\ 
&\leq CK\sum_{i=0}^{N}
(2^iR)^{\widetilde s-n/\widetilde q}.
\end{align}

Let us choose
\[
\delta:=\frac12\min\left\{s,\frac nq\right\}.
\]
Since $\widetilde s-n/\widetilde q=s-n/q$
and $0<\delta<s$, it follows from
\eqref{eq:hajlasz-large-increments} that
\[
\begin{aligned}
|v(x)-v(y)|
\leq CKR^{s-n/q}\sum_{i=0}^{N}2^{i(s-n/q)}\leq CKR^{s-n/q}\sum_{i=0}^{N}2^{i(s-\delta)} &\leq CKR^{s-n/q}2^{N(s-\delta)}\\
&\leq CKR^{\delta-n/q}|x-y|^{s-\delta},
\end{aligned}
\]
where in the last inequality we used $2^NR<2|x-y|$.
Therefore, we have
\[
\begin{aligned}
\int_{\{H(y)\leq H(x)\}\setminus B_R(x)}
\frac{|v(x)-v(y)|^q}{|x-y|^{n+sq}}\,\dd y \leq CK^qR^{\delta q-n}
\int_{\R^n\setminus B_R(x)}
\frac{\dd y}{|x-y|^{n+\delta q}}
&\leq CK^qR^{-n}\\
&=CK^{q-\widetilde q}H(x)^{\widetilde q},
\end{aligned}
\]
where in the last equality we used
\eqref{eq:hajlasz-radius}. Thus, we conclude
\begin{equation}\label{eq:hajlasz-large-distances}
\int_{\mathbb{R}^n}\int_{\{H(y)\leq H(x)\}\setminus B_R(x)}
\frac{|v(x)-v(y)|^q}{|x-y|^{n+sq}}\,\dd y\dd x
\leq CK^{q}.
\end{equation}
Combining \eqref{eq:hajlasz-small-distances}
and \eqref{eq:hajlasz-large-distances}, we obtain \eqref{eq:sharp-global-B}. This completes the proof.
\end{proof}

\begin{remark}\label{rem:modified-excess}
(i) We note that for any weak solution
$u\in W^{s,p}(\Omega)\cap L^{p-1}_{sp}(\R^n)$ of
$(-\Delta)^s_{p,A}u=f$ in a bounded domain $\Omega\subset\R^n$ and any constant $c\in\R$, the function $\widetilde u:=u-c$ is again a weak solution of $(-\Delta)^s_{p,A}\widetilde u=f$ in $\Omega$.

(ii) The excesses $E$ and $\widetilde E$ are defined in Definition~\ref{def:excess}. $\widetilde E$ is precisely the excess given by Nguyen, Ok and Song in \cite[(4.4)]{NOS}. Clearly
$\widetilde E(u;x_0,R)\le E(u;x_0,R)$, while the reverse estimate used in the superquadratic case is not available when $p<2$; see the discussion following \cite[(4.5)]{NOS}. We shall also use the elementary properties
\[
 \widetilde E(f+g;x_0,R)\le C\widetilde E(f;x_0,R)+C\widetilde E(g;x_0,R),
 \qquad
 \widetilde E(f;x_0,\rho R)\le C\rho^{-n/(p-1)}\widetilde E(f;x_0,R),
\]
$\rho\in(0,1)$, proved in \cite[Lemma 4.4]{NOS}.The infimum defining $\widetilde E$ is attained. Indeed, the map
\[
 c\longmapsto
 \left(\avgint_{B_R(x_0)}|u-c|^{p-1}\,\dd x\right)^{1/(p-1)}
 +\Tail(u-c;x_0,R)
\]
is continuous and tends to infinity as $|c|\to\infty$.

We note a elementary inequality below, for a related estimate for nonnegative $a,b$, see
\cite[proof of Theorem~1.4]{DKP16}.
\begin{lemma}\label{lem:cutoff-inequality}
Let $p>1$. There exists a constant $C=C(p)>0$
such that, for every $a,b\in\R$ and $\xi,\zeta\in[0,1]$,
\begin{equation}\label{eq:cutoff-inequality}
J_p(a-b)(a\xi^p-b\zeta^p)
\geq \frac14|a-b|^p(\xi^p+\zeta^p)
-C(|a|^p+|b|^p)|\xi-\zeta|^p.
\end{equation}
\end{lemma}

\begin{proof}
We use the identity
\[
 a\xi^p-b\zeta^p
 =\frac12(a-b)(\xi^p+\zeta^p)
 +\frac12(a+b)(\xi^p-\zeta^p).
\]
The mean value theorem gives
\[
 |\xi^p-\zeta^p|
 \le p\max\{\xi,\zeta\}^{p-1}|\xi-\zeta|
 \le p(\xi^p+\zeta^p)^{(p-1)/p}|\xi-\zeta|.
\]
Thus, Young's inequality yields
\begin{align*}
 &\frac12|a-b|^{p-1}|a+b|\,|\xi^p-\zeta^p|\le
 \frac14|a-b|^p(\xi^p+\zeta^p)
 +C(|a|^p+|b|^p)|\xi-\zeta|^p.
\end{align*}
Multiplying the above identity by $J_p(a-b)$
and using Young's inequality as above, we obtain
\eqref{eq:cutoff-inequality}.
\end{proof}

%The infimum defining $\widetilde E$ is attained. Indeed, the expression in square brackets is continuous in $c$ and tends to infinity as $|c|\to\infty$.
%For continuity, use
%\[
 %\bigl||u-c|^{p-1}-|u-d|^{p-1}\bigr|\le |c-d|^{p-1}
%\]
%in the local integral and in the tail. Coercivity follows by integrating
%$|c|^{p-1}\le |u-c|^{p-1}+|u|^{p-1}$ over $B_R(x_0)$.
\end{remark}

%\subsubsection{Caccioppoli inequality.}
The following Caccioppoli-type inequality follows from the standard Caccioppoli estimate recalled in Nguyen, Ok and Song \cite[Section 4.1]{NOS}, together with their local boundedness estimate \cite[Lemma 4.1]{NOS} and Remark~\ref{rem:modified-excess}. Related Caccioppoli estimates are given in Kuusi, Mingione, and Sire \cite[Lemmas~2.2 and~2.3]{KMS15cmp}; see also
\cite[Lemma~4.2]{NOS}. We include a complete proof to record the
estimate directly in terms of the modified excess $\widetilde E$.

\begin{lemma}\label{prop:cacc}
Let $s\in(0,1)$, $p\in(1,2)$, $R>0$, $x_0\in\R^n$, $\Lambda\ge1$ and fix some $A\in\cL_0(\Lambda)$. Moreover, assume that
$u\in W^{s,p}(B_R(x_0))\cap L^{p-1}_{sp}(\R^n)$ is a weak solution of
$(-\Delta)^s_{p,A}u=0$ in $B_R(x_0)$. Then we have the estimate
\begin{equation}
 \left(\avgint_{B_{R/2}(x_0)}\int_{B_{R/2}(x_0)}
 \frac{|u(x)-u(y)|^p}{|x-y|^{n+sp}}\,\dd y\dd x\right)^{1/p}
 \le C R^{-s}\widetilde{E}(u;x_0,R),
 \label{eq:caccioppoli}
\end{equation}
where $C=C(n,s,p,\Lambda)>0$.
\end{lemma}
% \begin{proposition}\label{prop:caccioppoli}
% Let $s\in(0,1)$, $p\in(1,2)$, $R>0$, $x_0\in\R^n$ and
% $\Lambda\ge1$, and let $A\in\cL_0(\Lambda)$. Assume that
% $u\in W^{s,p}(B_R(x_0))\cap L^{p-1}_{sp}(\R^n)$ is a weak
% solution of
% \[
% (-\Delta)^s_{p,A}u=0\qquad\text{in }B_R(x_0).
% \]
% Then
% \begin{equation}\label{eq:caccioppoli-excess}
% \left(
% \avgint_{B_{R/2}(x_0)}\int_{B_{R/2}(x_0)}
% \frac{|u(x)-u(y)|^p}{|x-y|^{n+sp}}\,\dd y\dd x
% \right)^{1/p}
% \le CR^{-s}E(u;x_0,R),
% \end{equation}
% where $C=C(n,s,p,\Lambda)>0$.
% \end{proposition}

\begin{proof}
Fix $c\in\R$ and set $v=u-c$.
By Remark~\ref{rem:modified-excess}, $v$ is a weak solution of the same homogeneous
equation in $B_R$. The local boundedness estimate with exponent
$p-1$, as in \cite[Lemma~4.1]{NOS}, gives
\[
\|v\|_{L^\infty(B_{3R/4})}
\le C\left[
\left(\avgint_{B_R}|v|^{p-1}\,\dd x\right)^{1/(p-1)}
+\Tail(v;x_0,R/2)\right].
\]
For $\rho\in\{R/2,3R/4\}$, splitting the tail integral into
$B_R\setminus B_\rho$ and $\R^n\setminus B_R$ yields
\[
\Tail(v;x_0,\rho)^{p-1}
\le C\avgint_{B_R}|v|^{p-1}\,\dd x
+C\Tail(v;x_0,R)^{p-1}.
\]
Consequently, we have
\begin{align*}
\|v\|_{L^\infty(B_{3R/4})}+\Tail(v;x_0,3R/4)\le C\left[
\left(\avgint_{B_R}|v|^{p-1}\,\dd x\right)^{1/(p-1)}
+\Tail(v;x_0,R)\right].
\end{align*}

Choose $\eta\in C_c^\infty(B_{5R/8})$ such that
$0\le\eta\le1$, $\eta=1$ in $B_{R/2}$ and
$|\nabla\eta|\le C/R$. Note that, $\varphi=v\eta^p$ is an admissible test function.
On $B_{3R/4}\times B_{3R/4}$, we apply
Lemma~\ref{lem:cutoff-inequality} with
\[
 (a,b,\xi,\zeta)=(v(x),v(y),\eta(x),\eta(y)).
\]
Since $\eta=1$ on $B_{R/2}$ and $\eta=0$ outside $B_{5R/8}$,
the weak formulation together with the properties \eqref{eq: conditions on A} of $A$ give
\begin{align*}
 \iint_{B_{R/2}\times B_{R/2}}
 \frac{|v(x)-v(y)|^p}{|x-y|^{n+sp}}\,\dd y\,\dd x
 &\le C\int_{B_{3R/4}} |v(x)|^p
 \left(\int_{B_{3R/4}}
 \frac{|\eta(x)-\eta(y)|^p}{|x-y|^{n+sp}}\,\dd y\right)\dd x\\
 &\quad+C\int_{B_{5R/8}} |v(x)|\eta(x)^p
 \left(\int_{\R^n\setminus B_{3R/4}}
 \frac{|v(x)-v(y)|^{p-1}}{|x-y|^{n+sp}}\,\dd y\right)\dd x.
\end{align*}
For $x\in B_{3R/4}$, the bound $|\nabla\eta|\le C/R$ gives
\[
 \int_{B_{3R/4}}
 \frac{|\eta(x)-\eta(y)|^p}{|x-y|^{n+sp}}\,\dd y
 \le \frac{C}{R^p}\int_0^{3R/2} t^{p-sp-1}\,\dd t
 \le CR^{-sp}.
\]
For $x\in B_{5R/8}$ and $y\notin B_{3R/4}$, we have
\[
 |x-y|\ge |y-x_0|-\frac{5R}{8}\ge \frac16|y-x_0|.
\]
Since $0<p-1<1$, it follows that
\begin{align*}
 \int_{\R^n\setminus B_{3R/4}}
 \frac{|v(x)-v(y)|^{p-1}}{|x-y|^{n+sp}}\,\dd y
 &\le C\int_{\R^n\setminus B_{3R/4}}
 \frac{|v(x)|^{p-1}+|v(y)|^{p-1}}{|y-x_0|^{n+sp}}\,\dd y\\
 &\le CR^{-sp}
 \left(|v(x)|^{p-1}+\Tail(v;x_0,3R/4)^{p-1}\right).
\end{align*}
Substituting these bounds and using $0\le\eta\le1$ and
$B_{5R/8}\subset B_{3R/4}$, we obtain
\begin{align*}
 \iint_{B_{R/2}\times B_{R/2}}
 \frac{|v(x)-v(y)|^p}{|x-y|^{n+sp}}\,\dd y\,\dd x
 &\le CR^{-sp}\int_{B_{3R/4}}|v|^p\,\dd x\\
 &\quad+CR^{-sp}\Tail(v;x_0,3R/4)^{p-1}
 \int_{B_{3R/4}}|v|\,\dd x.
\end{align*}
Applying Young's inequality, it follows that
\begin{align*}
\avgint_{B_{R/2}}\int_{B_{R/2}}
\frac{|v(x)-v(y)|^p}{|x-y|^{n+sp}}\,\dd y\dd x
&\le CR^{-sp}\bigl[
\|v\|_{L^\infty(B_{3R/4})}^p
+\|v\|_{L^\infty(B_{3R/4})}
\Tail(v;x_0,3R/4)^{p-1}\bigr]\\
&\le CR^{-sp}\bigl[
\|v\|_{L^\infty(B_{3R/4})}^p
+\varepsilon\|v\|^p_{L^\infty(B_{3R/4})}+c(\varepsilon)
\Tail(v;x_0,3R/4)^p\bigr].
\end{align*}
Combining this with the local boundedness and tail estimates
above, gives
\begin{align*}
\left(
\avgint_{B_{R/2}}\int_{B_{R/2}}
\frac{|u(x)-u(y)|^p}{|x-y|^{n+sp}}\,\dd y\dd x
\right)^{\frac1p}
\le CR^{-s}\left[
\left(\avgint_{B_R}|u-c|^{p-1}\,\dd x\right)^{\frac{1}{p-1}}
+\Tail(u-c;x_0,R)\right].
\end{align*}
Taking the infimum over $c\in\R$ proves \eqref{eq:caccioppoli}.
\end{proof}
%\subsubsection{Local boundedness.}
The following result follows from Nguyen, Ok and Song \cite[Lemma~4.1]{NOS}, applied with $q=p-1$ and an arbitrary constant $k=c$, together with a comparison of tails at fixed radii.

\begin{lemma}\label{prop:bounded}
Let $s\in(0,1)$, $p\in(1,2)$, $R>0$, $x_0\in\R^n$, $\Lambda\ge1$ and fix some $A\in\cL_0(\Lambda)$. Moreover, assume that
$u\in W^{s,p}(B_R(x_0))\cap L^{p-1}_{sp}(\R^n)$ is a weak solution of
$(-\Delta)^s_{p,A}u=0$ in $B_R(x_0)$. Then we have the estimate
\begin{equation}
\|u-(u)_{B_{R/2}(x_0)}\|_{L^\infty(B_{R/2}(x_0))}\le C\widetilde E(u;x_0,R),
 \label{eq:local-boundedness}
\end{equation}
where $C=C(n,s,p,\Lambda)>0$.
\end{lemma}
\begin{proof}
Fix $c\in\R$. Applying \cite[Lemma~4.1]{NOS} with $q=p-1$
and $k=c$ gives
\[
 \|u-c\|_{L^\infty(B_{R/2}(x_0))}
 \le C\left[
 \left(\avgint_{B_R(x_0)}|u-c|^{p-1}\,\dd x\right)^{1/(p-1)}
 +\Tail(u-c;x_0,R/2)\right].
\]
Splitting the tail integral into
$B_R(x_0)\setminus B_{R/2}(x_0)$ and
$\R^n\setminus B_R(x_0)$ yields
\[
 \Tail(u-c;x_0,R/2)
 \le C\left[
 \left(\avgint_{B_R(x_0)}|u-c|^{p-1}\,\dd x\right)^{1/(p-1)}
 +\Tail(u-c;x_0,R)\right].
\]
Consequently,
\begin{equation}\label{eq:arbitrary-constant-boundedness}
 \|u-c\|_{L^\infty(B_{R/2}(x_0))}
 \le C\left[
 \left(\avgint_{B_R(x_0)}|u-c|^{p-1}\,\dd x\right)^{1/(p-1)}
 +\Tail(u-c;x_0,R)\right].
\end{equation}
Since
\[
 \|u-(u)_{B_{R/2}(x_0)}\|_{L^\infty(B_{R/2}(x_0))}
 \le 2\|u-c\|_{L^\infty(B_{R/2}(x_0))},
\]
taking the infimum over $c\in\R$ proves
\eqref{eq:local-boundedness}.
\end{proof}

%\subsubsection{Higher H\"older regularity under locally constant coefficients.}
Next we show the higher H\"older regularity in the case when the coefficient is locally constant. In the subquadratic case the required regularity for the fractional $p$-Laplacian is due to Garain and Lindgren \cite[Theorem 1.2]{GL}.

\begin{lemma}\label{prop:holder-frozen}
Let $s\in(0,1)$, $p\in(1,2)$, $R>0$, $x_0\in\R^n$, $\Lambda\ge1$ and fix some $A\in\cL_0(\Lambda)$. In addition, fix some constant $b\in[\Lambda^{-1},\Lambda]$ and consider the locally frozen coefficient
\[
 \widetilde A(x,y):=
 \begin{cases}
 b,&(x,y)\in B_R(x_0)\times B_R(x_0),\\
 A(x,y),&(x,y)\notin B_R(x_0)\times B_R(x_0).
 \end{cases}
\]
Moreover, assume that
$u\in W^{s,p}(B_R(x_0))\cap L^{p-1}_{sp}(\R^n)$ is a weak solution of
$(-\Delta)^s_{p,\widetilde A}u=0$ in $B_R(x_0)$. Then for any
\[
 0<\alpha<\min\left\{\frac{sp}{p-1},1\right\}
\]
and any $\rho\in(0,1/4]$, we have the oscillation estimate
\begin{equation}\label{eq:frozen-oscillation}
 \osc_{B_{\rho R}(x_0)}u\le C\rho^\alpha \widetilde E(u;x_0,R),
\end{equation}
where $C=C(n,s,p,\Lambda,\alpha)>0$.
\end{lemma}

\begin{proof}
Fix $c\in\R$ and set $\widetilde u:=u-c$. Subtracting the weak formulation with coefficient $\widetilde A$ from the one with constant coefficient $b$ shows that
$(-\Delta_p)^s\widetilde u=f$ in $B_{R/2}(x_0)$, where
\[
 f(x):=\frac{1}{b}\int_{\R^n\setminus B_R(x_0)}
 (b-A(x,y))
 \frac{|\widetilde u(x)-\widetilde u(y)|^{p-2}(\widetilde u(x)-\widetilde u(y))}
 {|x-y|^{n+sp}}\,\dd y.
\]
For $x\in B_{R/2}(x_0)$ and $y\notin B_R(x_0)$, we have
$|x-y|\ge |y-x_0|/2$. Since $p-1\in(0,1)$, \eqref{eq:arbitrary-constant-boundedness} gives
\begin{align*}
 \|f\|_{L^\infty(B_{R/2}(x_0))}
 &\le C R^{-sp}\left[
 \|u-c\|_{L^\infty(B_{R/2}(x_0))}^{p-1}
 +\Tail(u-c;x_0,R)^{p-1}\right]\\
 &\le C R^{-sp}\left[
 \left(\avgint_{B_R(x_0)}|u-c|^{p-1}\,\dd x\right)^{1/(p-1)}
 +\Tail(u-c;x_0,R)\right]^{p-1}.
\end{align*}
In particular, $f\in L^\infty(B_{R/2}(x_0))$.
Choose $q<\infty$ sufficiently large so that
\[
 \Theta_q:=\min\left\{1,\frac{sp-n/q}{p-1}\right\}>\alpha.
\]
Garain and Lindgren \cite[Theorem~1.2]{GL}, with $\varepsilon=\Theta_q-\alpha$, applies on balls compactly contained in $B_{R/2}(x_0)$. A finite covering of $B_{R/4}(x_0)$ and the preceding bound give
\begin{align*}
 [u]_{C^\alpha(B_{R/4}(x_0))}
 &\le \frac C{R^\alpha}\left[
 \|\widetilde u\|_{L^\infty(B_{R/2}(x_0))}
 +\Tail(\widetilde u;x_0,R/2)
 +(R^{sp}\|f\|_{L^\infty(B_{R/2}(x_0))})^{1/(p-1)}\right]\\
 &\le \frac C{R^\alpha}\left[
 \left(\avgint_{B_R(x_0)}|u-c|^{p-1}\,\dd x\right)^{1/(p-1)}
 +\Tail(u-c;x_0,R)\right].
\end{align*}
Taking the infimum over $c\in\R$ and using
$\operatorname{diam}(B_{\rho R}(x_0))=2\rho R$ proves \eqref{eq:frozen-oscillation}.
\end{proof}

The following estimate follows from Lee and Song
\cite[Theorem~1.2]{LS}, Lemma~\ref{prop:cacc}, and
\eqref{eq:arbitrary-constant-boundedness}.

\begin{proposition}\label{prop:self-improve}
Let $s\in(0,1)$, $p\in(1,2)$, $R>0$, $x_0\in\R^n$,
$\Lambda\ge1$, and $A\in\cL_0(\Lambda)$. There exists
$\tau=\tau(n,s,p,\Lambda)\in(0,1-s)$ such that every weak solution
$u\in W^{s,p}(B_R(x_0))\cap L^{p-1}_{sp}(\R^n)$ of
$(-\Delta)^s_{p,A}u=0$ in $B_R(x_0)$ satisfies
\begin{equation}\label{eq:self-improvement-excess}
 \left(\avgint_{B_{R/4}(x_0)}\int_{B_{R/4}(x_0)}
 \frac{|u(x)-u(y)|^{p+\tau}}
 {|x-y|^{n+(s+\tau)(p+\tau)}}\,\dd y\dd x\right)^{1/(p+\tau)}
 \le C R^{-s-\tau}\widetilde E(u;x_0,R),
\end{equation}
where $C=C(n,s,p,\Lambda)>0$.
\end{proposition}

\begin{proof}
Let $\varepsilon_0>0$ be given by \cite[Theorem~1.2]{LS},
with $\lambda=1$. Set
\begin{equation*}\label{eq:self-improvement-parameters}
 \tau:=\frac12\min\left\{1-s,
 \frac{p^2\varepsilon_0}{p^2+n}\right\},
 \qquad
 \delta_\tau:=\frac{n\tau}{p(p+\tau)},
 \qquad
 \varepsilon_\tau:=\tau+\delta_\tau.
\end{equation*}
Then $0<\tau<1-s$,
$\varepsilon_\tau\le(1+n/p^2)\tau\le\varepsilon_0/2$, and
$0<\delta_\tau<\min\{\varepsilon_\tau,n/p\}$. Moreover,
\begin{equation*}\label{eq:self-improvement-identities}
 \frac{np}{n-\delta_\tau p}=p+\tau,
 \qquad
 s+\varepsilon_\tau-\delta_\tau=s+\tau,
 \qquad
 \frac np-\frac n{p+\tau}=\delta_\tau.
\end{equation*}
Apply \cite[Theorem~1.2]{LS} with $\varepsilon=\varepsilon_\tau$
and $\delta=\delta_\tau$ on
$B_{R/2}(x_0)\Subset B_R(x_0)$. Since the equation is homogeneous,
we obtain
\begin{align}
 [u]_{W^{s+\tau,p+\tau}(B_{R/4}(x_0))}
 &\le C R^{-\varepsilon_\tau}
 [u]_{W^{s,p}(B_{R/2}(x_0))}\notag\\
 &\quad+C R^{-s-\varepsilon_\tau+n/p}
 \Tail\bigl(u-(u)_{B_{R/4}(x_0)};x_0,3R/8\bigr).
 \label{eq:self-improvement-interior-LS}
\end{align}
For $c\in\R$, subadditivity, a splitting of the tail at radius $R$,
and \eqref{eq:arbitrary-constant-boundedness} give
\begin{align*}
 &\Tail\bigl(u-(u)_{B_{R/4}(x_0)};x_0,3R/8\bigr)\\
 &\qquad\le C\Tail(u-c;x_0,3R/8)
 +C\left|(u)_{B_{R/4}(x_0)}-c\right|\\
 &\qquad\le C\Tail(u-c;x_0,3R/8)
 +C\|u-c\|_{L^\infty(B_{R/2}(x_0))}\\
 &\qquad\le C\left[
 \left(\avgint_{B_R(x_0)}|u-c|^{p-1}\,\dd x\right)^{1/(p-1)}
 +\Tail(u-c;x_0,R)\right].
\end{align*}
Taking the infimum over $c\in\R$ and using
\eqref{eq:caccioppoli} in \eqref{eq:self-improvement-interior-LS},
we get
\[
 [u]_{W^{s+\tau,p+\tau}(B_{R/4}(x_0))}
 \le C R^{-s-\varepsilon_\tau+n/p}\widetilde E(u;x_0,R).
\]
Multiplying by $|B_{R/4}(x_0)|^{-1/(p+\tau)}$ and using
$n/p-n/(p+\tau)=\delta_\tau$ and
$\varepsilon_\tau-\delta_\tau=\tau$ proves
\eqref{eq:self-improvement-excess}.
\end{proof}

\section{Comparison estimates}\label{sec:comparison}

In this section, we establish comparison estimates for \eqref{eq:equation}. We first compare two homogeneous problems,
one with coefficient $A$ and the other with a locally frozen coefficient. We then estimate the difference between $u$ and
the solution of the homogeneous problem with coefficient $A$. Combining these estimates gives a comparison with a homogeneous
solution whose coefficient is constant on
$B_r(x_0)\times B_r(x_0)$.

\begin{lemma}\label{lem:coeff-comp}
Let $s\in(0,1)$, $p\in(1,2)$, $x_0\in\R^n$, $r>0$ and $A\in\cL_0(\Lambda)$. In addition, let
\[
 u\in W^{s,p}(B_{4r}(x_0))\cap L^{p-1}_{sp}(\R^n)
\]
be a weak solution of the equation
\begin{equation}
 (-\Delta)^s_{p,A}u=0\qquad\text{in }B_{4r}(x_0),
 \label{eq:comparison-homogeneous}
\end{equation}
and let
\[
 v\in W^{s,p}(B_{4r}(x_0))\cap L^{p-1}_{sp}(\R^n)
\]
 be the unique weak solution of 

\begin{equation}
 \begin{cases}
 (-\Delta)^s_{p,\widetilde A}v=0&\text{in }B_r(x_0),\\
 v=u&\text{a.e. in }\R^n\setminus B_r(x_0),
 \end{cases}
 \label{eq:comparison-coefficient-problem}
\end{equation}
where $\widetilde A\in\cL_0(\Lambda)$ satisfies $\widetilde A=A$ in
$(\R^n\times\R^n)\setminus(B_r(x_0)\times B_r(x_0))$. Then the function
$w:=u-v\in W^{s,p}_0(B_r(x_0))$ satisfies
\begin{align*}
 \left(r^{-n}\int_{\R^n}|w|^p\,\dd x\right)^{\frac1p}
 +r^s\left(r^{-n}\iint_{\R^n\times\R^n}
 \frac{|w(x)-w(y)|^p}{|x-y|^{n+sp}}\,\dd y\dd x\right)^{\frac1p}
 \le
 C\widetilde\omega(A-\widetilde A;x_0,r)^\gamma\widetilde E(u;x_0,4r),
\end{align*}
where $C=C(n,s,p,\Lambda)>0$, $\gamma=\gamma(n,s,p,\Lambda)\in(0,1)$ and
\[
 \widetilde\omega(A-\widetilde A;x_0,r):=
 \avgint_{B_r(x_0)}\avgint_{B_r(x_0)}
 |A(x,y)-\widetilde A(x,y)|\,\dd y\dd x.
\]
\end{lemma}

\begin{proof}
By \cite[Remark 3]{KKP16}, we have the existence and uniqueness solution of \eqref{eq:comparison-coefficient-problem}. To deal with the case $1<p<2$,
we recall that \cite[p.~74, estimate preceding (VII)]{Lindqvist06} for $X,Y\in\R$,
\begin{align}\label{subquadratic monotonicity}
 \big(\Jp(X)-\Jp(Y)\big)(X-Y)
 \ge c(|X|+|Y|)^{p-2}|X-Y|^2,
\end{align}
where $c=c(p)>0$. For any $\eta\in(0,1)$, this implies
\begin{equation}
 |X-Y|^p\le
 C\eta^{-(2-p)/p}\big(\Jp(X)-\Jp(Y)\big)(X-Y)
 +\eta |X|^p.
 \label{eq:subquadratic-monotonicity}
\end{equation}
Indeed, if $|X-Y|\le\eta^{1/p}|X|$, the second term controls the left-hand side. Otherwise $|X|\le\eta^{-1/p}|X-Y|$, and the monotonicity inequality gives the first term in \eqref{eq:subquadratic-monotonicity}.

Using $w$ as a test function in \eqref{eq:comparison-coefficient-problem} and \eqref{eq:comparison-homogeneous}, 
%which is possible in view of a standard density argument, 
and considering that $A(x,y)=\widetilde A(x,y)$ whenever $(x,y)\notin B_r(x_0)\times B_r(x_0)$, we obtain
\begin{align*}
 &\iint_{\R^n\times\R^n}\widetilde A(x,y)
 \frac{\big(\Jp(u(x)-u(y))-\Jp(v(x)-v(y))\big)(w(x)-w(y))}
 {|x-y|^{n+sp}}\,\dd y\dd x\\
 &\qquad=
 \iint_{B_r(x_0)\times B_r(x_0)}
 (\widetilde A(x,y)-A(x,y))
 \frac{\Jp(u(x)-u(y))(w(x)-w(y))}{|x-y|^{n+sp}}\,\dd y\dd x
 =:I.
\end{align*}
By \eqref{eq:subquadratic-monotonicity} and $w=u-v$,
\begin{align}\label{application of previous ineq}
 |w(x)-w(y)|^p
 &\le C\eta^{-(2-p)/p}
 \bigl(\Jp(u(x)-u(y))-\Jp(v(x)-v(y))\bigr)
 (w(x)-w(y))\nonumber\\
 &\quad+\eta|u(x)-u(y)|^p.
\end{align}
Since $\Jp$ is increasing,
 $\bigl(\Jp(u(x)-u(y))-\Jp(v(x)-v(y))\bigr)
 (w(x)-w(y))\ge0.$ Thus, using $\widetilde A(x,y)\ge\Lambda^{-1}$
and the identity defining $I$, we obtain
\begin{align*}
 &\iint_{B_{2r}(x_0)\times B_{2r}(x_0)}
 \frac{
 \bigl(\Jp(u(x)-u(y))-\Jp(v(x)-v(y))\bigr)
 (w(x)-w(y))}
 {|x-y|^{n+sp}}\,\dd y\dd x\\
 &\qquad\le
 \Lambda\iint_{\R^n\times\R^n}
 \widetilde A(x,y)
 \frac{
 \bigl(\Jp(u(x)-u(y))-\Jp(v(x)-v(y))\bigr)
 (w(x)-w(y))}
 {|x-y|^{n+sp}}\,\dd y\dd x
 =\Lambda I.
\end{align*}
Dividing the first inequality \eqref{application of previous ineq} by $|x-y|^{n+sp}$,
integrating over $B_{2r}(x_0)\times B_{2r}(x_0)$,
and using this bound gives
\begin{align*}
 \iint_{B_{2r}(x_0)\times B_{2r}(x_0)}
 \frac{|w(x)-w(y)|^p}{|x-y|^{n+sp}}\,\dd y\dd x
 &\le C\eta^{-(2-p)/p}I \notag\\
 &\quad+C\eta
 \iint_{B_{2r}(x_0)\times B_{2r}(x_0)}
 \frac{|u(x)-u(y)|^p}{|x-y|^{n+sp}}\,\dd y\dd x.
 \label{eq:comparison-energy}
\end{align*}
Moreover, by H\"older's inequality,
\begin{align*}
 I
 &\le C X^{1/p'}
 \left(
 \iint_{B_r(x_0)\times B_r(x_0)}
 \frac{|w(x)-w(y)|^p}{|x-y|^{n+sp}}\,\dd y\dd x
 \right)^{1/p}\notag\\
 &\le C X^{1/p'}
 \left(
 \iint_{B_{2r}(x_0)\times B_{2r}(x_0)}
 \frac{|w(x)-w(y)|^p}{|x-y|^{n+sp}}\,\dd y\dd x
 \right)^{1/p},
\end{align*}
where
\[
 X:={\iint}_{B_r(x_0)\times B_r(x_0)}
 |A-\widetilde A|^{p'}
 \frac{|u(x)-u(y)|^p}{|x-y|^{n+sp}}\,\dd y\dd x.
\]
Applying Young's inequality and absorbing the resulting term
involving $w$ into the left-hand side, we obtain
\begin{align}
 \iint_{B_{2r}(x_0)\times B_{2r}(x_0)}
 \frac{|w(x)-w(y)|^p}{|x-y|^{n+sp}}\,\dd y\dd x
 &\le C\eta^{-(2-p)/(p-1)}X \notag\\
 &\quad+C\eta
 \iint_{B_{2r}(x_0)\times B_{2r}(x_0)}
 \frac{|u(x)-u(y)|^p}{|x-y|^{n+sp}}\,\dd y\dd x.
 \label{eq:comparison-young}
\end{align}

Let $\tau=\tau(n,s,p,\Lambda)\in(0,1-s)$ be given by
Proposition \ref{prop:self-improve}. Choose
\[
 0<\delta<
 \min\left\{\tau,\frac{n\tau}{p(p+\tau)}\right\},
 \qquad
 q:=\frac{np}{n-\delta p}.
\]
Since $\delta<n\tau/[p(p+\tau)]<n/p$, the exponent $q$
is finite and satisfies
\[
 \frac1q=\frac1p-\frac{\delta}{n}
 >\frac1p-\frac{\tau}{p(p+\tau)}
 =\frac1{p+\tau}.
\]
Thus $p<q<p+\tau$. Moreover,
\begin{equation}\label{eq:comparison-exponents}
 \frac1q=\frac1p-\frac\delta n,
 \qquad
 \frac{(n+sp)q}{p}=n+(s+\delta)q.
\end{equation}
Since $0<s+\delta<s+\tau<1$ and $1<q<p+\tau$, we apply the
estimate~\cite[Proposition~2.5, (2.2)]{Now23a} to get
\[
 [u]_{W^{s+\delta,q}(B_r(x_0))}
 \le C r^{\tau-\delta+\frac{n}{q}-\frac{n}{p+\tau}}
 [u]_{W^{s+\tau,p+\tau}(B_r(x_0))}.
\]
Multiplying by $r^{s+\delta-n/q}$ and applying
Proposition~\ref{prop:self-improve} with $R=4r$, we obtain
\begin{align*}
 r^{s+\delta-n/q}
 [u]_{W^{s+\delta,q}(B_r(x_0))}
 &\le C r^{s+\tau-n/(p+\tau)}
 [u]_{W^{s+\tau,p+\tau}(B_r(x_0))}\\
 &\le C\widetilde E(u;x_0,4r).
\end{align*}
Also, Lemma~\ref{prop:cacc} with $R=4r$ gives
\[
 r^{s-n/p}[u]_{W^{s,p}(B_{2r}(x_0))}
 \le C\widetilde E(u;x_0,4r).
\]
Adding these estimates yields
\begin{align}
 &r^{s+\delta-n/q}
 \left(\iint_{B_r(x_0)\times B_r(x_0)}
 \frac{|u(x)-u(y)|^q}{|x-y|^{n+(s+\delta)q}}
 \,\dd y\dd x\right)^{1/q}\notag\\
 &\quad+r^{s-n/p}
 \left(\iint_{B_{2r}(x_0)\times B_{2r}(x_0)}
 \frac{|u(x)-u(y)|^p}{|x-y|^{n+sp}}
 \,\dd y\dd x\right)^{1/p}
 \le C\widetilde E(u;x_0,4r).
 \label{eq:comparison-higher-integrability}
\end{align}

% \begingroup\color{blue}
% Let $\tau=\tau(n,s,p,\Lambda)>0$ be given by
% Proposition~\ref{prop:self-improve}. Choose
% $0<\delta<\min\{\tau,n/p\}$ such that
% \[
%  2\delta<\tau+\frac{n\tau}{p(p+\tau)},
% \]
% and set
% \[
%  q:=\frac{np}{n-\delta p}>p.
% \]
% Then
% \begin{equation}\label{eq:comparison-exponents}
%  \frac1q=\frac1p-\frac\delta n,
%  \qquad
%  \frac{(n+sp)q}{p}=n+(s+\delta)q.
% \end{equation}
% Since $\delta<\tau$ and
% \[
%  s+\tau-\frac{n}{p+\tau}
%  -\left(s+\delta-\frac nq\right)
%  =\tau+\frac{n\tau}{p(p+\tau)}-2\delta>0,
% \]
% the Sobolev embedding on $B_r(x_0)$, applied to
% $u-(u)_{B_r(x_0)}$, and the fractional Poincar\'e inequality yield
% \[
%  r^{s+\delta-n/q}[u]_{W^{s+\delta,q}(B_r(x_0))}
%  \le C r^{s+\tau-n/(p+\tau)}
%  [u]_{W^{s+\tau,p+\tau}(B_r(x_0))}.
% \]
% Apply Proposition~\ref{prop:self-improve} with $R=4r$ to estimate
% the right-hand side. Proposition~\ref{prop:cacc}, also with $R=4r$,
% controls the $W^{s,p}$ seminorm on $B_{2r}(x_0)$. Thus
% \begin{align}
%  &r^{s+\delta-n/q}
%  \left(\iint_{B_r(x_0)\times B_r(x_0)}
%  \frac{|u(x)-u(y)|^q}{|x-y|^{n+(s+\delta)q}}
%  \,\dd y\dd x\right)^{1/q}\notag\\
%  &\quad+r^{s-n/p}
%  \left(\iint_{B_{2r}(x_0)\times B_{2r}(x_0)}
%  \frac{|u(x)-u(y)|^p}{|x-y|^{n+sp}}
%  \,\dd y\dd x\right)^{1/p}
%  \le C\widetilde E(u;x_0,4r).
%  \label{eq:comparison-higher-integrability}
% \end{align}
% \endgroup

Using H\"older's inequality once more, now with exponents $q/p$ and $q/(q-p)$, and using \eqref{eq:comparison-exponents}, we obtain
\begin{align}
 X
 &\le
 \left({\iint}_{B_r(x_0)\times B_r(x_0)}
 |A-\widetilde A|^{p'q/(q-p)}\,\dd y\dd x\right)^{(q-p)/q}
 \left({\iint}_{B_r(x_0)\times B_r(x_0)}
 \frac{|u(x)-u(y)|^q}{|x-y|^{n+(s+\delta)q}}\,\dd y\dd x\right)^{p/q}
 \notag\\
 &\le C r^{2n(q-p)/q}
 \widetilde\omega(A-\widetilde A;x_0,r)^{(q-p)/q}
 \left(
 \iint_{B_r(x_0)\times B_r(x_0)}
 \frac{|u(x)-u(y)|^q}{|x-y|^{n+(s+\delta)q}}\,\dd y\dd x
 \right)^{p/q}
 \notag\\
 &\le C r^{n-sp}
 \widetilde\omega(A-\widetilde A;x_0,r)^{(q-p)/q}
 \widetilde E(u;x_0,4r)^p.
 \label{eq:comparison-X}
\end{align}
Notice that
\[
 2n\frac{q-p}{q}+p\left(\frac nq-s-\delta\right)=n-sp.
\]
Since $|A-\widetilde A|\le\Lambda-\Lambda^{-1}$, we have
$\widetilde\omega(A-\widetilde A;x_0,r)<\Lambda$. Take any
$\eta$ such that
\[
 \left(\frac{\widetilde\omega(A-\widetilde A;x_0,r)}{\Lambda}
 \right)^{(p-1)(q-p)/q}<\eta<1.
\]
Then
\[
 \eta^{-(2-p)/(p-1)}
 \widetilde\omega(A-\widetilde A;x_0,r)^{(q-p)/q}
 \le \Lambda^{(q-p)/q}\eta.
\]
Substituting \eqref{eq:comparison-X} and
\eqref{eq:comparison-higher-integrability} into
\eqref{eq:comparison-young} therefore gives
\[
 [w]_{W^{s,p}(B_{2r}(x_0))}^{p}
 \le C\eta\,r^{n-sp}\widetilde E(u;x_0,4r)^p.
\]
Taking the infimum over these values of $\eta$, we obtain
\[
 \iint_{B_{2r}(x_0)\times B_{2r}(x_0)}
 \frac{|w(x)-w(y)|^p}{|x-y|^{n+sp}}\,\dd y\dd x
 \le C r^{n-sp}
 \widetilde\omega(A-\widetilde A;x_0,r)^{(p-1)(q-p)/q}
 \widetilde E(u;x_0,4r)^p.
\] Consequently,
\begin{align}
 &r^s\left(
 r^{-n}
 \iint_{B_{2r}(x_0)\times B_{2r}(x_0)}
 \frac{|w(x)-w(y)|^p}{|x-y|^{n+sp}}\,\dd y\dd x
 \right)^{1/p}\notag\\
 &\qquad\le
 C\widetilde\omega(A-\widetilde A;x_0,r)^\gamma \widetilde E(u;x_0,4r),
 \qquad
 \gamma:=\frac{(p-1)(q-p)}{pq}>0.
 \label{eq:comparison-coefficient-estimate}
\end{align}

Since $w=0$ a.e. in $B_{2r}(x_0)\setminus B_r(x_0)$, the fractional Poincar\'e inequality yields
\[
 \int_{B_r(x_0)}|w|^p\,\dd x
 \le Cr^{sp}
 \iint_{B_{2r}(x_0)\times B_{2r}(x_0)}
 \frac{|w(x)-w(y)|^p}{|x-y|^{n+sp}}\,\dd y\dd x.
\]
Moreover, using again that $w=0$ outside $B_r(x_0)$, we have
\begin{align*}
 {\iint}_{\R^n\times\R^n}
 \frac{|w(x)-w(y)|^p}{|x-y|^{n+sp}}\,\dd y\dd x
 &\le C
 \iint_{B_{2r}(x_0)\times B_{2r}(x_0)}
 \frac{|w(x)-w(y)|^p}{|x-y|^{n+sp}}\,\dd y\dd x\\
 &\quad+Cr^{-sp}\int_{B_r(x_0)}|w|^p\,\dd x.
\end{align*}
Together with \eqref{eq:comparison-coefficient-estimate}, these two estimates give the assertion.
\end{proof}

 % We have the following comparison estimate, which is the subquadratic counterpart of Proposition 3.2 in \cite{DN} and follows from Nguyen, Ok and Song \cite[Lemma 4.9]{NOS}.
The following comparison estimate is the subquadratic
counterpart of Proposition~3.2 in \cite{DN} and is
contained in the more general comparison estimates
established by Nguyen, Ok and Song
\cite[Lemma~4.9]{NOS}. 
% Since we only need an estimate
% for the difference of the solutions in $L^{p-1}(B_r(x_0))$,
% we give a direct proof based on bounded test
% functions and the interactions between the interior
% and the exterior of $B_r(x_0)$.

The proof in \cite{NOS} relies on the weighted estimate
in \cite[Lemma~4.6]{NOS}, which goes back to the argument
of Kuusi, Mingione and Sire in \cite[Lemma~3.1]{KMS15cmp}. In their proof, the authors used the test functions
\[
\varphi_\pm:=\pm\left[d^{1-\xi}-(d+w_\pm)^{1-\xi}\right],
\qquad d>0,\quad \xi>1,
\]
where $w$ denotes the difference between the inhomogeneous solution and its homogeneous replacement. Using these test functions, they derive weighted estimates for the fractional increments of $w$. Since we only need an estimate of $w$ in $L^{p-1}(B_r(x_0))$, we use the same test functions but estimate the interactions between $B_r(x_0)$ and its complement, where $w$ vanishes. This allows us to provide a direct proof avoiding the intermediate fractional differentiability estimates.
\begin{lemma}\label{prop:rhs-comp}
Let $s\in(0,1)$, $p\in(1,2)$, $r>0$, $x_0\in\R^n$ be such that $B_{4r}(x_0)\Subset\Omega$, and consider some $A\in\cL_0(\Lambda)$. Moreover, let $f$ be as in Definition~\ref{def:weak-solutions}. In addition, assume that $u\in W^{s,p}(\Omega)\cap L^{p-1}_{sp}(\R^n)$ is a weak solution of $(-\Delta)^s_{p,A}u=f$ in $\Omega$ and consider the weak solution $u_0\in W^{s,p}(B_{2r}(x_0))\cap L^{p-1}_{sp}(\R^n)$ of
\begin{equation*}
 \begin{cases}
 (-\Delta)^s_{p,A}u_0=0&\text{in }B_r(x_0),\\
 u_0=u&\text{a.e. in }\R^n\setminus B_r(x_0).
 \end{cases}
 \label{eq:rhs-comparison-problem}
\end{equation*}
Then
\begin{align}
 \left(\avgint_{B_r(x_0)}|u-u_0|^{p-1}\,\dd x\right)^{1/(p-1)}
 &\le C\left(r^{sp}\avgint_{B_{4r}(x_0)}|f|\,\dd x\right)^{1/(p-1)}
 \notag\\
 &\quad+C \widetilde{E}(u;x_0,4r)^{2-p}
 \left(r^{sp}\avgint_{B_{4r}(x_0)}|f|\,\dd x\right).
 \label{eq:rhs-comparison}
\end{align}
In particular, for every $\varepsilon\in(0,1)$,
\begin{align}
 \left(\avgint_{B_r(x_0)}|u-u_0|^{p-1}\,\dd x\right)^{1/(p-1)}
 &\le \varepsilon \widetilde{E}(u;x_0,4r)
 +C_\varepsilon
 \left(r^{sp}\avgint_{B_{4r}(x_0)}|f|\,\dd x\right)^{1/(p-1)}.
 \label{eq:rhs-comparison-epsilon}
\end{align}
The constants depend only on $n,s,p,\Lambda$ and, in \eqref{eq:rhs-comparison-epsilon}, also on $\varepsilon$.
\end{lemma}
\begin{proof}
We set $w:=u-u_0$. Since $w\in W^{s,p}(B_{2r})$ and $w=0$ a.e. in
$\R^n\setminus B_r$, we have $w\in W^{s,p}_0(B_r)$.

\medskip
\noindent
\textbf{Step 1.}
For $d>0$ and $\xi>1$, we consider the test functions
\[
\varphi_\pm:=\pm\left[d^{1-\xi}-(d+w_\pm)^{1-\xi}\right].
\]
Since $\varphi_\pm$ are Lipschitz functions of $w$ which vanish when $w=0$,
we have $\varphi_\pm\in W^{s,p}_0(B_r)$. Hence,
$\varphi_\pm$ are admissible as test functions.
Moreover, $|\varphi_\pm|\leq d^{1-\xi}$.

Subtracting the weak formulations for $u$ and $u_0$
with $\varphi_\pm$ as test functions, we obtain
\[
\begin{aligned}
&\iint_{\R^n\times\R^n}
A(x,y)
\frac{[J_p(u(x)-u(y))-J_p(u_0(x)-u_0(y))](\varphi_\pm(x)-\varphi_\pm(y))}
{|x-y|^{n+sp}}\,\dd y\,\dd x\\
&\qquad=\int_{B_r}f\varphi_\pm\,\dd x
\leq d^{1-\xi}\int_{B_r}|f|\,\dd x.
\end{aligned}
\]
Since $(u(x)-u(y))-(u_0(x)-u_0(y))=w(x)-w(y)$ and both
$\varphi_+$ and $\varphi_-$ are nondecreasing functions of $w$,
the monotonicity of $J_p$ implies that
\[
\begin{aligned}
[J_p(u(x)-u(y))-J_p(u_0(x)-u_0(y))](\varphi_\pm(x)-\varphi_\pm(y))\geq0.
\end{aligned}
\]
Since $w(y)=0$ for a.e. $y\in B_{2r}\setminus B_r$,
we have $\varphi_\pm(y)=0$ there. By the nonnegativity of the integrand and the ellipticity of $A$, we restrict the double integral to $B_r\times(B_{2r}\setminus B_r)$ and get
\[
\begin{aligned}
\int_{B_r}\int_{B_{2r}\setminus B_r}
\frac{J_p(u(x)-u(y))-J_p(u_0(x)-u_0(y))}
{|x-y|^{n+sp}}\varphi_\pm(x)
\,\dd y\,\dd x
\leq Cd^{1-\xi}\int_{B_r}|f|\,\dd x.
\end{aligned}
\]
Multiplying both sides by $d^{\xi-1}$ and noting that, for any fixed $\xi>1$,
\[
d^{\xi-1}\varphi_\pm(x)
=\pm\left[1-\left(\frac{d}{d+w_\pm(x)}\right)^{\xi-1}\right]
\to\pm\chi_{\{w_\pm>0\}}(x)
\quad\text{as }d\to0,
\]
we obtain, by Fatou's lemma,
\[
\begin{aligned}
\int_{B_r}\int_{B_{2r}\setminus B_r}
\frac{J_p(u(x)-u(y))-J_p(u_0(x)-u_0(y))}
{|x-y|^{n+sp}}(\pm\chi_{\{w_\pm>0\}}(x))
\,\dd y\,\dd x\leq C\int_{B_r}|f|\,\dd x.
\end{aligned}
\]
Since $u(y)=u_0(y)$ for a.e.
$y\in B_{2r}\setminus B_r$, we have
$(u(x)-u(y))-(u_0(x)-u_0(y))=w(x).$
Therefore, using \eqref{subquadratic monotonicity}, we obtain
\begin{align*}
[J_p(u(x)-u(y))-J_p(u_0(x)-u_0(y))]
(\pm\chi_{\{w_\pm>0\}}(x))&\geq C^{-1}
\frac{w_\pm(x)}
{(|u(x)-u(y)|+|u_0(x)-u_0(y)|)^{2-p}}\\
&\geq C^{-1}
\frac{w_\pm(x)}
{(|u(x)-u(y)|+|w(x)|)^{2-p}},
\end{align*}
where in the last inequality we used $|u_0(x)-u_0(y)| \leq |u(x)-u(y)|+|w(x)|.$
%Here and in what follows, the quotients are understood
%to be zero whenever their denominators vanish.
Combining the above estimates, we arrive at
\[
\int_{B_r}\int_{B_{2r}\setminus B_r}
\frac{w_\pm(x)}
{(|u(x)-u(y)|+|w(x)|)^{2-p}}
\frac{\dd y\,\dd x}{|x-y|^{n+sp}}
\leq C\int_{B_r}|f|\,\dd x.
\]
Adding the two inequalities and using $w_++w_-=|w|$, we get
\[
\int_{B_r}\int_{B_{2r}\setminus B_r}
\frac{|w(x)|}
{(|u(x)-u(y)|+|w(x)|)^{2-p}}
\frac{\dd y\,\dd x}{|x-y|^{n+sp}}
\leq C\int_{B_r}|f|\,\dd x.
\]
Since $|x-y|\leq3r$ for
$(x,y)\in B_r\times(B_{2r}\setminus B_r)$ and
$|B_{2r}\setminus B_r|=(2^n-1)|B_r|$, we conclude that
\begin{equation}\label{eq:comparison-weighted}
\fint_{B_r}\fint_{B_{2r}\setminus B_r}
\frac{|w(x)|}
{(|u(x)-u(y)|+|w(x)|)^{2-p}}
\,\dd y\,\dd x
\leq Cr^{sp}\fint_{B_{4r}}|f|\,\dd x.
\end{equation}

\medskip
\noindent
\textbf{Step 2.}
Applying H\"older's inequality with conjugate
exponents $1/(p-1)$ and $1/(2-p)$, we obtain
\[
\begin{aligned}
&\fint_{B_r}|w(x)|^{p-1}\,\dd x\\
&=\fint_{B_r}\fint_{B_{2r}\setminus B_r}
\left(\frac{|w(x)|}
{(|u(x)-u(y)|+|w(x)|)^{2-p}}\right)^{p-1}
(|u(x)-u(y)|+|w(x)|)^{(2-p)(p-1)}
\,\dd y\,\dd x\\
&\leq\left(
\fint_{B_r}\fint_{B_{2r}\setminus B_r}
\frac{|w(x)|}
{(|u(x)-u(y)|+|w(x)|)^{2-p}}
\,\dd y\,\dd x\right)^{p-1}\\
&\times\left(
\fint_{B_r}\fint_{B_{2r}\setminus B_r}
(|u(x)-u(y)|+|w(x)|)^{p-1}
\,\dd y\,\dd x\right)^{2-p}\\
&\leq C\left(r^{sp}\fint_{B_{4r}}|f|\,\dd x\right)^{p-1}\left(
\fint_{B_r}\fint_{B_{2r}\setminus B_r}
(|u(x)-u(y)|+|w(x)|)^{p-1}
\,\dd y\,\dd x\right)^{2-p},
\end{aligned}
\]
where in the last inequality we used \eqref{eq:comparison-weighted}.
Moreover, since $p-1\in(0,1)$, for any $c\in\R$,
we have
\[
\begin{aligned}
(|u(x)-u(y)|+|w(x)|)^{p-1}\leq |u(x)-c|^{p-1}+|u(y)-c|^{p-1}
+|w(x)|^{p-1}.
\end{aligned}
\]
% Consequently,
% \[
% \begin{aligned}
% &\fint_{B_r}\fint_{B_{2r}\setminus B_r}
% (|u(x)-u(y)|+|w(x)|)^{p-1}
% \,\dd y\,\dd x\leq C\fint_{B_{4r}}|u-c|^{p-1}\,\dd x
% +\fint_{B_r}|w|^{p-1}\,\dd x.
% \end{aligned}
% \]
Combining the estimates above and taking
the $1/(p-1)$-th power, we obtain
\[
\begin{aligned}
\left(\fint_{B_r}|w|^{p-1}\,\dd x\right)^{\frac1{p-1}}&\leq C\left(r^{sp}\fint_{B_{4r}}|f|\,\dd x\right)
\left(\fint_{B_{4r}}|u-c|^{p-1}\,\dd x
\right)^{\frac{2-p}{p-1}}\\
&+C\left(r^{sp}\fint_{B_{4r}}|f|\,\dd x\right)
\left(\fint_{B_r}|w|^{p-1}\,\dd x
\right)^{\frac{2-p}{p-1}}\\
&\leq C\left(r^{sp}\fint_{B_{4r}}|f|\,\dd x\right)
\left(\fint_{B_{4r}}|u-c|^{p-1}\,\dd x
\right)^{\frac{2-p}{p-1}}\\
&+\frac12
\left(\fint_{B_r}|w|^{p-1}\,\dd x\right)^{\frac1{p-1}}
+C\left(r^{sp}\fint_{B_{4r}}|f|\,\dd x
\right)^{\frac1{p-1}},
\end{aligned}
\]
where in the last inequality we used Young's inequality
with conjugate exponents $1/(2-p)$ and $1/(p-1)$.
Absorbing the term involving $w$, we arrive at
\[
\begin{aligned}
\left(\fint_{B_r}|w|^{p-1}\,\dd x\right)^{\frac1{p-1}}
\leq C\left(r^{sp}\fint_{B_{4r}}|f|\,\dd x
\right)^{\frac1{p-1}}+C\left(\fint_{B_{4r}}|u-c|^{p-1}\,\dd x
\right)^{\frac{2-p}{p-1}}
\left(r^{sp}\fint_{B_{4r}}|f|\,\dd x\right).
\end{aligned}
\]
Since $c\in\R$ is arbitrary, taking the infimum over
$c\in\R$ and recalling the definition of $\widetilde E$
yields
\[
\begin{aligned}
\left(\fint_{B_r}|u-u_0|^{p-1}\,\dd x
\right)^{\frac1{p-1}}
&\leq C\left(r^{sp}\fint_{B_{4r}}|f|\,\dd x
\right)^{\frac1{p-1}}\\
&\quad+C\widetilde E(u;x_0,4r)^{2-p}
\left(r^{sp}\fint_{B_{4r}}|f|\,\dd x\right).
\end{aligned}
\]
This proves \eqref{eq:rhs-comparison}. To prove \eqref{eq:rhs-comparison-epsilon}, we use Young's inequality once again with conjugate exponents $1/(2-p)$ and $1/(p-1)$.
\end{proof}

Combining the previous two comparison estimates, we have the following result.

\begin{lemma}\label{cor:full-comp}
Let $s\in(0,1)$, $p\in(1,2)$, $x_0\in\R^n$, $r>0$ be such that $B_{16r}(x_0)\Subset\Omega$, and let $f$ be as in Definition~\ref{def:weak-solutions}. Moreover, assume that $A\in\cL_0(\Lambda)$. In addition, let $u\in W^{s,p}(\Omega)\cap L^{p-1}_{sp}(\R^n)$ be a weak solution of $(-\Delta)^s_{p,A}u=f$ in $\Omega$. Let $u_0\in W^{s,p}(B_{8r}(x_0))\cap L^{p-1}_{sp}(\R^n)$ be the weak solution of
\begin{equation*}
 \begin{cases}
 (-\Delta)^s_{p,A}u_0=0&\text{in }B_{4r}(x_0),\\
 u_0=u&\text{a.e. in }\R^n\setminus B_{4r}(x_0),
 \end{cases}
 \label{eq:full-comparison-homogeneous}
\end{equation*}
and let $v\in W^{s,p}(B_{8r}(x_0))\cap L^{p-1}_{sp}(\R^n)$ be the unique weak solution of
\begin{equation*}
 \begin{cases}
 (-\Delta)^s_{p,\widetilde A_{r,x_0}}v=0&\text{in }B_r(x_0),\\
 v=u_0&\text{a.e. in }\R^n\setminus B_r(x_0),
 \end{cases}
 \label{eq:full-comparison-frozen}
\end{equation*}
where
\[
 \widetilde A_{r,x_0}(x,y):=
 \begin{cases}
 (A)_{r,x_0},&(x,y)\in B_r(x_0)\times B_r(x_0),\\
 A(x,y),&(x,y)\notin B_r(x_0)\times B_r(x_0).
 \end{cases}
\]
Then, for every $\varepsilon\in(0,1)$,
\begin{align}
 &\left(r^{-n}\int_{\R^n}|u-v|^{p-1}\,\dd x\right)^{1/(p-1)}
 \notag\\
 &\qquad\le
 C\bigl(\omega(A;x_0,r)^\gamma+\varepsilon\bigr)\widetilde E(u;x_0,16r)
 +C_\varepsilon\left(r^{sp}\avgint_{B_{16r}(x_0)}|f|\,\dd x\right)^{1/(p-1)},
 \label{eq:full-comparison}
\end{align}
where $C=C(n,s,p,\Lambda)>0$, $\gamma\in(0,1)$, and
\[
 \omega(A;x_0,r):=\avgint_{B_r(x_0)}\avgint_{B_r(x_0)}
 |A(x,y)-(A)_{r,x_0}|\,\dd y\dd x.
\]
\end{lemma}

\begin{proof}
Since $p-1\in(0,1)$, we have
\begin{align}
 \left(r^{-n}\int_{\R^n}|u-v|^{p-1}\,\dd x\right)^{1/(p-1)}
 &\le C\left(r^{-n}\int_{\R^n}|u-u_0|^{p-1}\,\dd x\right)^{1/(p-1)}
 \notag\\
 &\quad+C\left(r^{-n}\int_{\R^n}|u_0-v|^{p-1}\,\dd x\right)^{1/(p-1)}.
 \label{eq:full-comparison-splitting}
\end{align}
Applying Lemma~\ref{prop:rhs-comp} with radius $4r$ gives
\begin{align*}
 \left(r^{-n}\int_{\R^n}|u-u_0|^{p-1}\,\dd x\right)^{1/(p-1)}
 \le C\varepsilon \widetilde E(u;x_0,16r)
 +C_\varepsilon\left(r^{sp}\avgint_{B_{16r}}|f|\,\dd x\right)^{1/(p-1)}.
 \label{eq:full-comparison-rhs}
\end{align*}
On the other hand, Lemma~\ref{lem:coeff-comp} gives the coefficient comparison with $\widetilde{E}$. Since $p-1<p$, H\"older's inequality gives
\begin{equation*}
 \left(r^{-n}\int_{\R^n}|u_0-v|^{p-1}\,\dd x\right)^{1/(p-1)}
 \le C\omega(A;x_0,r)^\gamma\widetilde E(u_0;x_0,4r).
 \label{eq:full-comparison-coefficient}
\end{equation*}
By Remark~\ref{rem:modified-excess},
\[
 \widetilde E(u_0;x_0,4r)
 \le C\widetilde E(u;x_0,4r)+C\widetilde E(u-u_0;x_0,4r).
\]
The property of $\widetilde{E}$ from Remark~\ref{rem:modified-excess} yields
\[
 \widetilde E(u;x_0,4r)\le C \widetilde E(u;x_0,16r).
\]
Moreover, $u-u_0=0$ in $\R^n\setminus B_{4r}(x_0)$, and hence, by taking the constant zero in the definition of $\widetilde E$ and using Lemma~\ref{prop:rhs-comp} with radius $4r$,
\begin{align*}
 \widetilde E(u-u_0;x_0,4r)
 &\le \left(\avgint_{B_{4r}}|u-u_0|^{p-1}\,\dd x\right)^{1/(p-1)}\\
 &\le \varepsilon \widetilde E(u;x_0,16r)
 +C_\varepsilon\left(r^{sp}\avgint_{B_{16r}}|f|\,\dd x\right)^{1/(p-1)}.
\end{align*}
Consequently,
\begin{equation}
 \widetilde E(u_0;x_0,4r)
 \le C \widetilde E(u;x_0,16r)
 +C_\varepsilon\left(r^{sp}\avgint_{B_{16r}}|f|\,\dd x\right)^{1/(p-1)}.
 \label{eq:full-comparison-excess}
\end{equation}
Combining \eqref{eq:full-comparison-splitting}--\eqref{eq:full-comparison-excess}, and using $\omega(A;x_0,r)\le2\Lambda$, yields \eqref{eq:full-comparison}.
\end{proof}

\section{Bounds on fractional sharp maximal functions}\label{sec:sharp-maximal}

We begin with an excess decay estimate. For $1<p<2$, we have $\widetilde E\le E$, but no reverse bound holds in general (Remark~\ref{rem:modified-excess}). We therefore work with the modified excess $\widetilde E$.

\begin{lemma}[Excess decay]\label{lem:excess-decay}
Let $\Omega$ be a bounded open set in $\R^n$. Let $s\in(0,1)$, $p\in(1,2)$, $R>0$, $x_0\in\R^n$ be such that $B_R(x_0)\Subset\Omega$, and let $A\in\cL_0(\Lambda)$. Moreover, let $f$ be as in Definition~\ref{def:weak-solutions} and let
$u\in W^{s,p}(\Omega)\cap L^{p-1}_{sp}(\R^n)$ be a weak solution of
$(-\Delta)^s_{p,A}u=f$ in $\Omega$. Fix
\[
 0<t_0<\min\left\{\frac{sp}{p-1},1\right\}.
\]
Then for every $\varepsilon\in(0,1)$ and every $\rho\in(0,1]$,
\begin{align}
 \widetilde E(u;x_0,\rho R)
 &\le C\left[
 \rho^{t_0}
 +\rho^{-n/(p-1)}\bigl(\omega(A;x_0,R)^\gamma+\varepsilon\bigr)
 \right]\widetilde E(u;x_0,R)
 \notag\\
 &\quad+C_\varepsilon\rho^{-n/(p-1)}
 \left(R^{sp}\avgint_{B_R(x_0)}|f(x)|\,\dd x\right)^{1/(p-1)},
 \label{eq:excess-decay}
\end{align}
where $C=C(n,s,p,\Lambda,t_0)>0$ and $\gamma\in(0,1).$
\end{lemma}

\begin{proof}
We complete the proof into two steps. We set
\[
 F:=\left(R^{sp}\avgint_{B_R}|f|\,\dd x\right)^{1/(p-1)}.
\]
\textbf{Step 1. Decay for the frozen equation.}
Let $R_0>0$ and let
$v\in W^{s,p}(B_{R_0})\cap L^{p-1}_{sp}(\R^n)$
be a weak solution of
$(-\Delta)^s_{p,\widetilde A_{R_0,x_0}}v=0$ in $B_{R_0}$, where
$\widetilde A_{R_0,x_0}\in\cL_0(\Lambda)$ is constant on
$B_{R_0}\times B_{R_0}$. Denote $\widetilde E_0:=\widetilde E(v;x_0,R_0)$.
By Lemma~\ref{prop:holder-frozen} with $\alpha=t_0$,
\begin{equation}\label{eq:modified-frozen-oscillation}
 \osc_{B_{\sigma R_0}}v
 \le C\sigma^{t_0}\widetilde E_0,
 \qquad 0<\sigma\le\tfrac14.
\end{equation}

Fix $0<\sigma\le\tfrac14$ and by definition, we have $|v(y)-(v)_{B_{\sigma R_0}}|\le \osc_{B_{\sigma R_0}}v$ for almost every $y\in B_{\sigma R_0}.$
Thus, by \eqref{eq:modified-frozen-oscillation}, we obtain
\begin{align*}
 \widetilde E(v;x_0,\sigma R_0)
 &\le \left(\avgint_{B_{\sigma R_0}}|v(y)-(v)_{B_{\sigma R_0}}|^{p-1}\,\dd y\right)^{1/(p-1)}
      +\Tail(v-(v)_{B_{\sigma R_0}};x_0,\sigma R_0)\\
 &\le C\sigma^{t_0}\widetilde E_0+\Tail(v-(v)_{B_{\sigma R_0}};x_0,\sigma R_0).
\end{align*}
It remains to estimate the tail. To estimate the tail, we follow
the proof of \cite[Lemma~4.5]{NOS}, using
\eqref{eq:modified-frozen-oscillation} in place of \cite[(4.10)]{NOS}.

For almost every $y\in B_{R_0/4}\setminus B_{\sigma R_0}$, the ball
centered at $x_0$ with radius $\min\{2|y-x_0|,R_0/4\}$ contains
both $y$ and $B_{\sigma R_0}$. Hence \eqref{eq:modified-frozen-oscillation}
gives
\[
 |v(y)-(v)_{B_{\sigma R_0}}|
 \le C\left(\frac{|y-x_0|}{R_0}\right)^{t_0}\widetilde E_0.
\]
For the integral outside $B_{R_0/4}$, let $c_0$ be a minimizing
constant for $\widetilde E_0$. By \eqref{eq:arbitrary-constant-boundedness}, we have
\[
 |(v)_{B_{\sigma R_0}}-c_0|\le \|v-c_0\|_{L^\infty(B_{R_0/2})}
 \le C\widetilde E_0.
\]
%Using $|v-(v)_{B_{\sigma R_0}}|^{p-1}\le |v-c_0|^{p-1}+|(v)_{B_{\sigma R_0}}-c_0|^{p-1}$ and splitting
%the exterior integral at radius $R_0$, we bound its contribution to
%$\Tail(v-(v)_{B_{\sigma R_0}};x_0,\sigma R_0)^{p-1}$ by
%$C\sigma^{sp}\widetilde E_0^{p-1}$. Integrating the annular bound
%in polar coordinates and adding the exterior contribution, we obtain
%\[
 %\Tail(v-(v)_{B_{\sigma R_0}};x_0,\sigma R_0)^{p-1}
% \le C\widetilde E_0^{p-1}
 %\left[
  % \sigma^{sp}\int_\sigma^{1/4} a^{t_0(p-1)-sp-1}\,\dd a
   %+\sigma^{sp}
% \right]
% \le C\sigma^{t_0(p-1)}\widetilde E_0^{p-1},
%\]
%where the last inequality uses $t_0(p-1)<sp$. o
Using $|v-(v)_{B_{\sigma R_0}}|^{p-1}
\leq |v-c_0|^{p-1}
+|(v)_{B_{\sigma R_0}}-c_0|^{p-1},$ we estimate
the exterior integral as
\[
\begin{aligned}
&(\sigma R_0)^{sp}
\int_{\R^n\setminus B_{R_0/4}}
\frac{|v(y)-(v)_{B_{\sigma R_0}}|^{p-1}}
{|y-x_0|^{n+sp}}\,\dd y\\
&\quad\leq C\sigma^{sp}
\left[
\avgint_{B_{R_0}}|v-c_0|^{p-1}\,\dd y
+\Tail(v-c_0;x_0,R_0)^{p-1}
+|(v)_{B_{\sigma R_0}}-c_0|^{p-1}
\right]\\
&\quad\leq C\sigma^{sp}\widetilde E_0^{p-1}.
\end{aligned}
\]
On the other hand, integrating on the annulus, we have
\[
\begin{aligned}
(\sigma R_0)^{sp}
\int_{B_{R_0/4}\setminus B_{\sigma R_0}}
\frac{|v(y)-(v)_{B_{\sigma R_0}}|^{p-1}}
{|y-x_0|^{n+sp}}\,\dd y&\leq C(\sigma R_0)^{sp}R_0^{-t_0(p-1)}
\widetilde E_0^{p-1}
\int_{\sigma R_0}^{R_0/4}
\rho^{t_0(p-1)-sp-1}\,\dd\rho\\
&\quad= C\sigma^{sp}\widetilde E_0^{p-1}
\int_\sigma^{1/4}a^{t_0(p-1)-sp-1}\,\dd a.
\end{aligned}
\]
Combining the above estimates, we obtain
\[
\begin{aligned}
\Tail(v-(v)_{B_{\sigma R_0}};
x_0,\sigma R_0)^{p-1}
&\leq C\widetilde E_0^{p-1}
\left[
\sigma^{sp}\int_\sigma^{1/4}
a^{t_0(p-1)-sp-1}\,\dd a+\sigma^{sp}
\right]\\
&\leq C\sigma^{t_0(p-1)}\widetilde E_0^{p-1},
\end{aligned}
\]
where the last inequality follows from
$t_0(p-1)<sp$.
Taking the
$1/(p-1)$-th power and adding the local bound from
\eqref{eq:modified-frozen-oscillation} gives
\begin{equation}\label{eq:frozen-excess-decay}
 \widetilde E(v;x_0,\sigma R_0)
 \le C\sigma^{t_0}\widetilde E(v;x_0,R_0),
 \qquad 0<\sigma\le\tfrac14.
\end{equation}

\textbf{Step 2. Comparison with the frozen solution.}
For $1/64\le \rho\le 1$, the scaling property of $\widetilde E$ in
Remark~\ref{rem:modified-excess} gives
\[
 \widetilde E(u;x_0,\rho R)
 \le C\rho^{-n/(p-1)}\widetilde E(u;x_0,R)
 \le C\rho^{t_0}\widetilde E(u;x_0,R),
\]
since $\rho^{-n/(p-1)-t_0}\le 64^{n/(p-1)+t_0}$. This proves
\eqref{eq:excess-decay} in this range.

Suppose now that $0<\rho<1/64$. Set $r:=R/16$ and let $v$ be the
comparison function from Lemma~\ref{cor:full-comp}. Its coefficient
is constant on $B_r\times B_r$. Since $B_r\subset B_R$, we have
\[
 \omega(A;x_0,r)
 \le 2\avgint_{B_r}\avgint_{B_r}
       |A(x,y)-(A)_{R,x_0}|\,\dd y\,\dd x
 \le 2\cdot 16^{2n}\omega(A;x_0,R).
\]

Taking $c=0$ in the definition of $\widetilde E(u-v;x_0,r)$ and using
$r^{sp}|y-x_0|^{-n-sp}\le r^{-n}$ for $y\notin B_r$, we obtain
\begin{align*}
 \widetilde E(u-v;x_0,r)
 &\le C\left(r^{-n}\int_{\R^n}|u-v|^{p-1}\,\dd x\right)^{1/(p-1)}\\
 &\le C\bigl(\omega(A;x_0,R)^\gamma+\varepsilon\bigr)
       \widetilde E(u;x_0,R)+C_\varepsilon F,
\end{align*}
where the second inequality follows from \eqref{eq:full-comparison}
with $16r=R$, and
$F=\bigl(R^{sp}\avgint_{B_R}|f|\,\dd x\bigr)^{1/(p-1)}$.

Since $\rho R=16\rho r<r/4$, the scaling estimate in
Remark~\ref{rem:modified-excess} now gives
\begin{align}
 \widetilde E(u-v;x_0,\rho R)
 &\le C(16\rho)^{-n/(p-1)}\widetilde E(u-v;x_0,r)\notag\\
 &\le C\rho^{-n/(p-1)}
       \bigl(\omega(A;x_0,R)^\gamma+\varepsilon\bigr)
       \widetilde E(u;x_0,R)
       +C_\varepsilon\rho^{-n/(p-1)}F.
 \label{eq:excess-decay-error}
\end{align}

At radius $r=R/16$, the triangle and scaling inequalities in
Remark~\ref{rem:modified-excess}, together with the bound for
$\widetilde E(u-v;x_0,r)$ above, yield
\[
 \widetilde E(v;x_0,r)
 \le C\widetilde E(u;x_0,r)+C\widetilde E(u-v;x_0,r)
 \le C\widetilde E(u;x_0,R)+C_\varepsilon F.
\]
Here we used $\omega(A;x_0,R)\le 2\Lambda$ and $\varepsilon<1$.
Applying \eqref{eq:frozen-excess-decay} from Step~1 with $R_0=r$
and $\sigma=16\rho$ gives
\begin{align}
 \widetilde E(v;x_0,\rho R)
 &\le C(16\rho)^{t_0}\widetilde E(v;x_0,r)\notag\\
 &\le C\rho^{t_0}\widetilde E(u;x_0,R)+C_\varepsilon\rho^{t_0}F.
 \label{eq:excess-decay-frozen}
\end{align}

Finally, by the triangle inequality of $\widetilde{E}$ from Remark \ref{rem:modified-excess} once again, we have
\[
 \widetilde E(u;x_0,\rho R)
 \le C\widetilde E(v;x_0,\rho R)+C\widetilde E(u-v;x_0,\rho R).
\]
Combining \eqref{eq:excess-decay-frozen} and
\eqref{eq:excess-decay-error}, and using
$\rho^{t_0}\le\rho^{-n/(p-1)}$, proves \eqref{eq:excess-decay}.
\end{proof}

\begin{definition}[Modified nonlocal fractional sharp maximal function]\label{def:modified-sharp}
Let $R>0$, $t\in[0,1]$, and $u\in L^{p-1}_{sp}(\R^n)$. We define
\begin{equation*}
 \widetilde{\N}^{\#}_{R,t}(u)(x)
 :=\sup_{0<r\le R}r^{-t}\widetilde E(u;x,r),\quad x\in\R^n.
 \label{eq:modified-sharp}
\end{equation*}
\end{definition}

Following the proof of \cite[Theorem~4.4]{DN}, we derive a pointwise maximal function bound in terms of the modified excess.

\begin{theorem}[Pointwise maximal function bound]\label{thm:modified-pointwise}
Let $s\in(0,1)$, $p\in(1,2)$, $R>0$, $x_0\in\R^n$ be such that $B_R(x_0)\Subset\Omega$, and let $f$ be as in Definition~\ref{def:weak-solutions}. Fix
\[
 0<t<\min\left\{\frac{sp}{p-1},1\right\}.
\]
There exists $\delta=\delta(n,s,p,\Lambda,t)\in(0,1)$ such that, if $A\in\cL_0(\Lambda)$ is $\delta$-vanishing in $B_R(x_0)$, then every weak solution
$u\in W^{s,p}(\Omega)\cap L^{p-1}_{sp}(\R^n)$ of
$(-\Delta)^s_{p,A}u=f$ in $\Omega$ satisfies
\begin{equation}
 \widetilde{\N}^{\#}_{R,t}(u)(x_0)
 \le C\left[
 R^{-t}\widetilde E(u;x_0,R)
 +\M_{R,sp-t(p-1)}(f)(x_0)^{1/(p-1)}
 \right],
 \label{eq:modified-pointwise-bound}
\end{equation}
where $C=C(n,s,p,\Lambda,t)>0$. The constants $\delta$ and $C$ can be chosen uniformly for $t$ in any
compact subset of $\bigl(0,\min\{sp/(p-1),1\}\bigr)$.
\end{theorem}
\begin{proof}
Fix $0<t_+<\min\{sp/(p-1),1\}$ and let $0<t\le t_+$. Set
\[
 t_0:=\frac12\left(t_++\min\left\{\frac{sp}{p-1},1\right\}\right).
\]
Then $t\le t_+<t_0<\min\{sp/(p-1),1\}$. We apply
Lemma~\ref{lem:excess-decay} with this fixed $t_0$. For $\eta\in(0,R)$, set
\[
 \widetilde{\N}^{\#,\eta}_{R,t}(u)(x_0)
 :=\sup_{\eta\le r\le R}r^{-t}\widetilde E(u;x_0,r).
\]
Remark~\ref{rem:modified-excess} gives,
\[
 \widetilde{\N}^{\#,\eta}_{R,t}(u)(x_0)
 \le C\eta^{-t}\left(\frac R\eta\right)^{n/(p-1)}
       \widetilde E(u;x_0,R)<\infty.
\]
Let $\rho\in(0,1)$ and $r\in[\eta,R]$. If $r/\rho\ge R$, then
$r\ge\rho R$, and Remark~\ref{rem:modified-excess} gives
\begin{equation}\label{eq:modified-large-scales}
 r^{-t}\widetilde E(u;x_0,r)
 \le C\rho^{-n/(p-1)-t}R^{-t}\widetilde E(u;x_0,R).
\end{equation}
If $r/\rho<R$, then $\eta\le r/\rho<R$ and
$\omega(A;x_0,r/\rho)\le\delta$. Applying Lemma~\ref{lem:excess-decay}
on $B_{r/\rho}(x_0)$ and using the definitions of the two maximal
functions from Definition~\ref{def:modified-sharp} and Definition~\ref{defn:sharp maximal function} , we obtain, for every $\varepsilon_0\in(0,1)$,
\begin{align}
 r^{-t}\widetilde E(u;x_0,r)
 &\le C_0\left[
 \rho^{t_0-t}
 +\rho^{-n/(p-1)-t}\bigl(\delta^\gamma+\varepsilon_0\bigr)
 \right]\widetilde{\N}^{\#,\eta}_{R,t}(u)(x_0)
 \notag\\
 &\quad+C_{\varepsilon_0}\rho^{-n/(p-1)-t}
 \M_{R,sp-t(p-1)}(f)(x_0)^{1/(p-1)}.
 \label{eq:modified-small-scales}
\end{align}
Since $t_0>t_+$, we first choose $\rho\in(0,1)$ so that
\[
 C_0\rho^{t_0-t_+}\le\frac14.
\]
With this $\rho$, choose $\varepsilon_0,\delta\in(0,1)$ so that
\[
 C_0\rho^{-n/(p-1)-t_+}\varepsilon_0\le\frac18,
 \qquad
 C_0\rho^{-n/(p-1)-t_+}\delta^\gamma\le\frac18.
\]
For every $0<t\le t_+$, the coefficient of
$\widetilde{\N}^{\#,\eta}_{R,t}(u)(x_0)$ in
\eqref{eq:modified-small-scales} is therefore at most $1/2$.
Taking the supremum over $r\in[\eta,R]$ in
\eqref{eq:modified-large-scales} and \eqref{eq:modified-small-scales}
gives
\[
 \widetilde{\N}^{\#,\eta}_{R,t}(u)(x_0)
 \le \frac12\widetilde{\N}^{\#,\eta}_{R,t}(u)(x_0)
 +C\left[
 R^{-t}\widetilde E(u;x_0,R)
 +\M_{R,sp-t(p-1)}(f)(x_0)^{1/(p-1)}
 \right],
\]
where $C=C(n,s,p,\Lambda,t_+)$. Thus we have
\[
 \frac12\widetilde{\N}^{\#,\eta}_{R,t}(u)(x_0)
 \le C\left[
 R^{-t}\widetilde E(u;x_0,R)
 +\M_{R,sp-t(p-1)}(f)(x_0)^{1/(p-1)}
 \right].
\]
Letting $\eta\to 0$ gives \eqref{eq:modified-pointwise-bound}.
For a single $t$ we may take $t_+=t$. For a nonempty compact subset
$\mathcal{C}\subset(0,\min\{sp/(p-1),1\})$, taking $t_+=\max \mathcal{C}$ gives the same $\delta$ and $C$ for every $t\in \mathcal{C}$.
\end{proof}
For $p\geq 2$, H\"older's inequality gives, on every ball $B$,
\[
 \avgint_B |u-(u)_B|\,\dd x
 \leq
 \left(\avgint_B |u-(u)_B|^{p-1}\,\dd x\right)^{1/(p-1)}.
\]
This yields the comparison $\M^\#_{R,t}(u)\leq \N^\#_{R,t}(u)$;
see~\cite[(4.4)]{DN}. Together with Proposition~\ref{prop:sharp-pointwise}, this immediately gives a nonlocal Campanato-type estimate.

For $1<p<2$, however, the concavity of $a\mapsto a^{p-1}$
gives the reverse inequality between the above oscillation
terms, and hence the same argument does not apply.
To establish the corresponding estimate in the
subquadratic case, we revisit the proof of Proposition~\ref{prop:sharp-pointwise}, replacing the
integral averages by the constants associated with the
modified excess.

%In the following lemma, motivated by the classical Campanato
%argument, we instead estimate $|u(x)-u(y)|$ in terms of
%$\widetilde{\N}^\#_{R,t}(u)$ and then derive a bound for
%$\M^\#_{R/4,t}(u).$

\begin{lemma}[Nonlocal Campanato type estimate]\label{lem:modified-to-classical-sharp}
Let $t\in(0,1]$, $R>0$, and let $u\in L^{p-1}_{sp}(\R^n)$. Set
\[
 G(x):=\widetilde{\N}^{\#}_{R,t}(u)(x),\quad x\in\R^n.
\]
Then for almost every $x,y\in\R^n$ with $|x-y|\le R/4$, we have the estimate
\begin{equation}
 |u(x)-u(y)|
 \le C|x-y|^t\bigl(G(x)+G(y)\bigr),
 \label{eq:modified-pointwise-difference}
\end{equation}
where $C=C(n,p,t)>0$. Consequently, for almost every $x\in\R^n$,
\begin{equation}
 \M^\#_{R/4,t}(u)(x)
 \le C\left[G(x)+\M_{R/4,0}(G)(x)\right].
 \label{eq:modified-to-classical-sharp}
\end{equation}
\end{lemma}

\begin{proof}
For every $x\in\R^n$ and $0<r\le R$, choose $c_{x,r}\in\R$ such that
\begin{equation}
 \left(\avgint_{B_r(x)}|u-c_{x,r}|^{p-1}\,\dd z\right)^{1/(p-1)}
 +\Tail(u-c_{x,r};x,r)
 \le\widetilde E(u;x,r).
 \label{eq:almost-minimizing-constant}
\end{equation}
Since $p-1\in(0,1)$, for $z\in B_{r/2}(x)$ we have
\[
 |c_{x,r}-c_{x,r/2}|^{p-1}
 \le |u(z)-c_{x,r}|^{p-1}+|u(z)-c_{x,r/2}|^{p-1}.
\]
Averaging and using \eqref{eq:almost-minimizing-constant} gives
\begin{equation*}
 |c_{x,r}-c_{x,r/2}|
 \le C\bigl[\widetilde E(u;x,r)+\widetilde E(u;x,r/2)\bigr]
 \le Cr^tG(x).
 \label{eq:dyadic-constant-difference}
\end{equation*}
Iterating over dyadic radii,
\begin{equation}
 |c_{x,r}-c_{x,2^{-k}r}|
 \le Cr^tG(x)\sum_{j=0}^{k-1}2^{-jt}
 \le Cr^tG(x).
 \label{eq:dyadic-telescoping}
\end{equation}
At a Lebesgue point $x$ of $u$ with $G(x)<\infty$, we have
\[
 |c_{x,\rho}-u(x)|^{p-1}
 \le \avgint_{B_\rho(x)}|u-c_{x,\rho}|^{p-1}\,\dd z
 +\avgint_{B_\rho(x)}|u(z)-u(x)|^{p-1}\,\dd z.
\]
The first term tends to zero by \eqref{eq:almost-minimizing-constant} and $\widetilde E(u;x,\rho)\le\rho^tG(x)$, while the second tends to zero by Lebesgue differentiation. Thus $c_{x,\rho}\to u(x)$ as $\rho\to0$. Letting $k\to\infty$ in \eqref{eq:dyadic-telescoping}, we obtain
\begin{equation}
 |u(x)-c_{x,r}|\le Cr^tG(x).
 \label{eq:pointwise-constant-approximation}
\end{equation}

Now let $r:=|x-y|\le R/4$. Since $B_r(y)\subset B_{2r}(x)$, the same subadditivity argument, followed by \eqref{eq:almost-minimizing-constant}, gives
\begin{align}
 |c_{x,2r}-c_{y,r}|\le C\widetilde E(u;x,2r)+C\widetilde E(u;y,r)\le Cr^t\bigl(G(x)+G(y)\bigr).
 \label{eq:neighboring-constants}
\end{align}
Combining \eqref{eq:pointwise-constant-approximation}--\eqref{eq:neighboring-constants} proves \eqref{eq:modified-pointwise-difference}. Finally, for $0<r\le R/4$,
\begin{align*}
 \avgint_{B_r(x)}|u-(u)_{B_r(x)}|\,\dd y
 &\le2\avgint_{B_r(x)}|u(y)-u(x)|\,\dd y\\
 &\le Cr^t\left[G(x)+\avgint_{B_r(x)}G(y)\,\dd y\right].
\end{align*}
Dividing by $r^t$ and taking the supremum proves \eqref{eq:modified-to-classical-sharp}.
\end{proof}

% \begin{remark}\label{rem:local-modified-to-classical-sharp}
% Suppose $u\in L^{p-1}_{sp}(\R^n)$ and let
% $G$ be as in Lemma~\ref{lem:modified-to-classical-sharp}.
% For Lebesgue points $x,y$ of $u$ with $0<|x-y|\le R/4$,
% \eqref{eq:modified-pointwise-difference} holds if
% $B_{2|x-y|}(x)\Subset\Omega$. Indeed, this ball contains
% $B_{|x-y|}(y)$ and every smaller ball used in the proof.
% As a consequence, \eqref{eq:modified-to-classical-sharp} holds for almost
% every $x$ with $B_{R/2}(x)\Subset\Omega$, since
% $B_{2|x-y|}(x)\subset B_{R/2}(x)$ for $y\in B_r(x)$ and $0<r\le R/4$.
% \end{remark}

\begin{lemma}[Change of centre]\label{lem:change-of-center}
Let $u\in L^{p-1}_{sp}(\R^n)$, $x_0\in\R^n$, and $R>0$.
If $z\in B_{3R/4}(x_0)$ and $0<r\le R/4$, then
\begin{equation}\label{eq:cz-change-of-center}
 \widetilde E(u;z,r)
 \le C\left(\frac Rr\right)^{n/(p-1)}
       \widetilde E(u;x_0,R),
\end{equation}
where $C=C(n,s,p)$.
\end{lemma}
\begin{proof}
Fix $c\in\R$. Since $B_r(z)\subset B_R(x_0)$, we have
\[
 \left(\avgint_{B_r(z)}|u-c|^{p-1}\,\dd y\right)^{1/(p-1)}
 \le \left(\frac Rr\right)^{n/(p-1)}
 \left(\avgint_{B_R(x_0)}|u-c|^{p-1}\,\dd y\right)^{1/(p-1)}.
\]

For $y\in B_R(x_0)\setminus B_r(z)$, we have $|y-z|\ge r$.
For $y\in\R^n\setminus B_R(x_0)$, we have
\[
 |y-z|\ge |y-x_0|-|z-x_0|
 \ge |y-x_0|-\frac{3R}{4}
 \ge \frac14|y-x_0|.
\]
Splitting the integral over these two sets, we obtain
\begin{align*}
 \Tail(u-c;z,r)^{p-1}
 \le r^{-n}\int_{B_R(x_0)}|u-c|^{p-1}\,\dd y
 +4^{n+sp}\left(\frac rR\right)^{sp}
         \Tail(u-c;x_0,R)^{p-1}.
\end{align*}
Since $1<p<2$, for $a,b\ge0$ we have
\[
 (a+b)^{1/(p-1)}
 \le 2^{(2-p)/(p-1)}
     \left(a^{1/(p-1)}+b^{1/(p-1)}\right).
\]
Hence, using $r^{-n}|B_R|=|B_1|(R/r)^n$, we get
\begin{align*}
 \Tail(u-c;z,r)
 \le C\left(\frac Rr\right)^{n/(p-1)}
      \left(\avgint_{B_R(x_0)}|u-c|^{p-1}\,\dd y\right)^{1/(p-1)}
 +C\left(\frac rR\right)^{sp/(p-1)}
         \Tail(u-c;x_0,R).
\end{align*}

Since $(r/R)^{sp/(p-1)}\le 1\le (R/r)^{n/(p-1)}$, the two
estimates give
\begin{align*}
 \widetilde E(u;z,r)
 &=\inf_{c\in\R}
   \left[
    \left(\avgint_{B_r(z)}|u-c|^{p-1}\,\dd y\right)^{1/(p-1)}
    +\Tail(u-c;z,r)
   \right]\\
 &\le C\left(\frac Rr\right)^{n/(p-1)}
   \inf_{c\in\R}
   \left[
    \left(\avgint_{B_R(x_0)}|u-c|^{p-1}\,\dd y\right)^{1/(p-1)}
    +\Tail(u-c;x_0,R)
   \right]\\
 &=C\left(\frac Rr\right)^{n/(p-1)}
     \widetilde E(u;x_0,R).
 \qedhere
\end{align*}
\end{proof}

\section{Proof of Theorem~\ref{thm:CZ}}\label{sec:proof-cz}

With the estimates established in the previous sections, we now prove
Theorem~\ref{thm:CZ} along the lines of \cite{DN}. We first prove the
estimate on the unit ball and then rescale and cover.

\begin{lemma}[Local Calder\'on-Zygmund estimate]\label{lem:local-CZ}
Let $s\in(0,1)$, $p\in(1,2)$ and $\Lambda\ge1$. Fix
\[
 s\le t<\min\left\{\frac{sp}{p-1},1\right\}
\]
and set $\beta_t:=sp-t(p-1)$. Let
\[
 q\in\left(
 \max\left\{1,\frac{n}{n(p-1)+\beta_t}\right\},
 \frac{n}{\beta_t}
 \right),
 \qquad
 q^*:=\frac{nq(p-1)}{n-\beta_tq}.
\]
There exists $\delta=\delta(n,s,p,\Lambda,t)>0$ such that, if
$A\in\cL_0(\Lambda)$ is $(\delta,1/4)$-BMO in $B_1$,
$f\in L^q(B_1)$ also satisfies the assumptions of
Definition~\ref{def:weak-solutions} on $B_1$, and
$u\in W^{s,p}(B_1)\cap L^{p-1}_{sp}(\R^n)$ is a weak solution of
$(-\Delta)^s_{p,A}u=f$ in $B_1$, then
\begin{equation}
 [u]_{W^{t,q^*}(B_{1/2})}
 \le C\left[
 \widetilde E(u;0,1)+\|f\|_{L^q(B_1)}^{1/(p-1)}
 \right],
 \label{eq:local-cz}
\end{equation}
where $C=C(n,s,p,\Lambda,t,q)>0$.
\end{lemma}

\begin{proof}
Extend $f$ by zero outside $B_1$. Fix
\[
 t<t_+<\min\left\{\frac{sp}{p-1},1\right\},
\]
with $t_+$ depending only on $s,p,t$. Since $q^*>1$, we may choose
$\varepsilon>0$ sufficiently small such that $t_\varepsilon:=t+\varepsilon\le t_+$
and, setting
\[
 \beta_\varepsilon:=sp-t_\varepsilon(p-1),
 \qquad
 q_\varepsilon^*:=\frac{nq(p-1)}{n-\beta_\varepsilon q},
\]
we have
\begin{equation}\label{eq:local-cz-exponents}
 1<q_\varepsilon^*<q^*,
 \qquad
 t-\frac{n}{q^*}=t_\varepsilon-\frac{n}{q_\varepsilon^*}.
\end{equation}
Since $t_+$ depends only on $s,p,t$ and the constant
$\delta$ in Theorem~\ref{thm:modified-pointwise}
can be chosen uniformly for $t<t_{\varepsilon}<t_{+},$
we may choose $\delta=\delta(n,s,p,\Lambda,t)$
independently of $q$.

For $x\in B_{3/4}$, apply Theorem~\ref{thm:modified-pointwise} on $B_{1/4}(x)\Subset B_1$ to obtain
\begin{equation}
 G(x):=\widetilde{\N}^{\#}_{1/4,t_\varepsilon}(u)(x)
 \le C\left[
 \widetilde E(u;x,1/4)+\M_{\beta_\varepsilon}(f)(x)^{1/(p-1)}
 \right].
 \label{eq:local-cz-G-pointwise}
\end{equation}
Now the change of centre Lemma~\ref{lem:change-of-center}, with $x_0=0$, $R=1$ and $r=1/4$, gives
\begin{equation}\label{eq:change-of-center}
 \widetilde E(u;x,1/4)\le C\widetilde E(u;0,1)
 \qquad (x\in B_{3/4}).
\end{equation}
Using \eqref{eq:local-cz-G-pointwise}--\eqref{eq:change-of-center} and
Proposition~\ref{prop:fractional-maximal} with $\beta=\beta_\varepsilon$, we obtain
\begin{equation}\label{eq:local-cz-G}
 \|G\|_{L^{q^*_{\varepsilon}}(B_{3/4})}
 \le C\left[
 \widetilde E(u;0,1)+\|f\|_{L^q(B_1)}^{1/(p-1)}
 \right],
\end{equation}
where we used
\[
 \frac{q^*_{\varepsilon}}{p-1}
 =\frac{nq}{n-\beta_\varepsilon q}.
\]

Choose a minimizing constant $c$ in the definition of
$\widetilde E(u;0,1)$. Applying the nonlocal Campanato-type
estimate (Lemma~\ref{lem:modified-to-classical-sharp})
with $R=1/4$ and $t=t_\varepsilon$, we obtain
\begin{equation}\label{eq:local-cz-pointwise-difference}
 |u(x)-u(y)|\le C|x-y|^{t_\varepsilon}
 \bigl(G(x)+G(y)\bigr)
\end{equation}
for Lebesgue points $x\in B_{5/8}$ and $y\in B_{3/4}$
with $G(x),G(y)<\infty$ and $|x-y|\leq 1/16$.
Since $B_{1/16}(x)\subset B_{3/4}$ for every
$x\in B_{5/8}$, by 
\eqref{eq:local-cz-pointwise-difference} and H\"older's
inequality, we have for almost every $x\in B_{5/8}$,
\begin{align*}
 |u(x)-c|^{p-1}
 &\leq \avgint_{B_{1/16}(x)} |u(y)-c|^{p-1}\,\dd y
     +\avgint_{B_{1/16}(x)} |u(x)-u(y)|^{p-1}\,\dd y\\
 &\leq C\left[\widetilde E(u;0,1)^{p-1}
     +G(x)^{p-1}
     +\|G\|_{L^{q_\varepsilon^*}(B_{3/4})}^{p-1}\right].
\end{align*}
where we used H\"older's inequality with $q_\varepsilon^*>p-1$, and $B_{1/16}(x)\subset B_{3/4}$.
Taking the $(p-1)$-th root and using \eqref{eq:local-cz-G}, we obtain
\begin{equation}\label{eq:local-cz-oscillation}
 \|u-c\|_{L^{q_\varepsilon^*}(B_{5/8})}
 \le C\left[\widetilde E(u;0,1)
 +\|f\|_{L^q(B_1)}^{1/(p-1)}\right].
\end{equation}
Choose $\eta\in C_c^\infty(B_{5/8})$ such that
$0\leq\eta\leq1$ and $\eta\equiv1$ in $B_{1/2}$.
Set $v:=\eta(u-c)$ in $B_{5/8}$ and extend $v$ by
zero to $\R^n$. Also define
\[
H(x):=C_0\bigl(G(x)+|u(x)-c|\bigr)\chi_{B_{5/8}}(x),
\]
where the expression is understood to be zero outside
$B_{5/8}$ and $C_0$ is sufficiently large. We verify the pointwise inequality in Lemma~\ref{lem: required lemma} for the above defined $v$ and $H$ by considering the following four cases.

\medskip
\noindent
\textit{Case 1: $x,y\in B_{5/8}$ with $|x-y|\leq 1/16$.}
Using \eqref{eq:local-cz-pointwise-difference} and
the fact that
$|\eta(x)-\eta(y)|\leq C\min\{|x-y|,1\}
\leq C|x-y|^{t_\varepsilon}$, we obtain
\[
\begin{aligned}
|v(x)-v(y)|
&\leq |u(x)-u(y)|
+|\eta(x)-\eta(y)||u(y)-c|\\
&\leq C|x-y|^{t_\varepsilon}
\bigl(G(x)+G(y)+|u(y)-c|\bigr)\\
&\leq |x-y|^{t_\varepsilon}\bigl(H(x)+H(y)\bigr).
\end{aligned}
\]

\medskip
\noindent
\textit{Case 2: $x,y\in B_{5/8}$ with $|x-y|>1/16$.}
Since $0\leq\eta\leq1$ and
$1\leq16^{t_\varepsilon}|x-y|^{t_\varepsilon}$,
we have
\[
\begin{aligned}
|v(x)-v(y)|
&\leq |u(x)-c|+|u(y)-c|\\
&\leq C|x-y|^{t_\varepsilon}
\bigl(|u(x)-c|+|u(y)-c|\bigr)\\
&\leq |x-y|^{t_\varepsilon}\bigl(H(x)+H(y)\bigr).
\end{aligned}
\]

\medskip
\noindent
\textit{Case 3: $x\in B_{5/8}$ and $y\notin B_{5/8}$.}
Since $v(y)=\eta(y)=H(y)=0$, we obtain
\[
\begin{aligned}
|v(x)-v(y)|
&=|\eta(x)-\eta(y)||u(x)-c|\\
&\leq C|x-y|^{t_\varepsilon}|u(x)-c|\\
&\leq |x-y|^{t_\varepsilon}\bigl(H(x)+H(y)\bigr).
\end{aligned}
\]
The case where $x\notin B_{5/8}$ and $y\in B_{5/8}$
follows by symmetry.

\medskip
\noindent
\textit{Case 4: $x,y\notin B_{5/8}$.}
Since $v(x)=v(y)=H(x)=H(y)=0$, the desired
inequality holds trivially.

\medskip
Combining the above estimates, we conclude that
\[
|v(x)-v(y)|
\leq |x-y|^{t_\varepsilon}\bigl(H(x)+H(y)\bigr)
\]
for all $x,y\in\R^n$ outside a set of measure zero.
Moreover, since $u\in L^1(B_1)$, we have
$v\in L^1_{\mathrm{loc}}(\R^n)$. By
\eqref{eq:local-cz-G} and \eqref{eq:local-cz-oscillation},
we also have $H\in L^{q_\varepsilon^*}(\R^n)$ and
\[
\begin{aligned}
\|H\|_{L^{q_\varepsilon^*}(\R^n)}
&\leq C\left[
\|G\|_{L^{q_\varepsilon^*}(B_{5/8})}
+\|u-c\|_{L^{q_\varepsilon^*}(B_{5/8})}
\right]\\
&\leq C\left[\widetilde E(u;0,1)
+\|f\|_{L^q(B_1)}^{1/(p-1)}\right].
\end{aligned}
\]
% Choose $\eta\in C_c^\infty(B_{5/8})$ such that $0\le\eta\le1$ and
% $\eta\equiv1$ in $B_{1/2}$. Set $v:=\eta(u-c)$ in $B_{5/8}$ and extend
% $v$ by zero to $\R^n$. Also define
% \[
%  H(x):=C_0\bigl(G(x)+|u(x)-c|\bigr)\chi_{B_{5/8}}(x),
% \]
% where the expression is understood to be zero outside $B_{5/8}$
% and $C_0$ is sufficiently large. As in the proof of
% Proposition~\ref{prop:sharp-sobolev}, using
% \eqref{eq:local-cz-pointwise-difference} for pairs in $B_{5/8}$ with
% $|x-y|\le 1/16$, and the bound
% $|\eta(x)-\eta(y)|\le C\min\{|x-y|,1\}$, we obtain
% \[
%  |v(x)-v(y)|\le |x-y|^{t_\varepsilon}\bigl(H(x)+H(y)\bigr)
% \]
% for all $x,y\in\R^n$ outside a set of measure zero. For the remaining
% pairs in $B_{5/8}$ with $|x-y|>1/16$, this inequality follows directly
% from $|v(x)-v(y)|\le |u(x)-c|+|u(y)-c|$.
% By \eqref{eq:local-cz-G} and \eqref{eq:local-cz-oscillation},
% $v,H\in L^{q_\varepsilon^*}(\R^n)$ and
% \[
%  \|H\|_{L^{q_\varepsilon^*}(\R^n)}
%  \le C\left[\widetilde E(u;0,1)
%  +\|f\|_{L^q(B_1)}^{1/(p-1)}\right].
% \]
Applying Lemma~\ref{lem: required lemma} with $\widetilde s=t_\varepsilon$,
$\widetilde q=q_\varepsilon^*$, $s=t$ and with $q^*$ 
in place of $q$, in view of \eqref{eq:local-cz-exponents},
we obtain
\[
 [u]_{W^{t,q^*}(B_{1/2})}
 \le [v]_{W^{t,q^*}(\R^n)}
 \le C\|H\|_{L^{q_\varepsilon^*}(\R^n)}
 \le C\left[
 \widetilde E(u;0,1)
 +\|f\|_{L^q(B_1)}^{1/(p-1)}
 \right].
\]
This proves \eqref{eq:local-cz}.
\end{proof}

\begin{proof}[Proof of Theorem~\ref{thm:CZ}]
Fix $B_R(x_0)\subset\Omega$ and set $r:=\min\{R/8,R_0\}$. Note that
\begin{equation}\label{eq:cz-radius-ratio}
 \frac{R}{r}\le 8+\frac{\max\{\operatorname{diam}(\Omega),1\}}{R_0}.
\end{equation}
For every $z\in B_{R/2}(x_0)$, we have $B_r(z)\Subset B_R(x_0)$.
Consider the rescaled functions
\[
 u_z(x):=u(rx+z),\qquad f_z(x):=r^{sp}f(rx+z),\qquad
 A_z(x,y):=A(rx+z,ry+z).
\]
Since $r\le R_0$, the rescaled coefficient $A_z$ is $(\delta,1/4)$-BMO
in $B_1$. Applying Lemma~\ref{lem:local-CZ} to $u_z$ and scaling back,
we obtain
\begin{equation}\label{eq:cz-rescaled-local}
 [u]_{W^{t,q^*}(B_{r/2}(z))}
 \le C\left[r^{n/q^*-t}\widetilde E(u;z,r)
 +\|f\|_{L^q(B_r(z))}^{1/(p-1)}\right],
\end{equation}
where we used the identity
\begin{equation*}\label{eq:cz-scaling}
 t-\frac{n}{q^*}=\frac{sp-n/q}{p-1}.
\end{equation*}
Combining \eqref{eq:cz-rescaled-local} with
Lemma~\ref{lem:change-of-center}, and using the inclusion
$B_r(z)\subset B_R(x_0)$, we obtain
\[
\begin{aligned}
[u]_{W^{t,q^*}(B_{r/2}(z))}
&\leq C r^{n/q^*-t}
\left(\frac Rr\right)^{n/(p-1)}
\widetilde E(u;x_0,R)
+C\|f\|_{L^q(B_R(x_0))}^{1/(p-1)}\\
&= C R^{n/q^*-t}
\left(\frac Rr\right)^{t-n/q^*+n/(p-1)}
\widetilde E(u;x_0,R)
+C\|f\|_{L^q(B_R(x_0))}^{1/(p-1)}\\
&\leq C R^{n/q^*-t}\widetilde E(u;x_0,R)
+C\|f\|_{L^q(B_R(x_0))}^{1/(p-1)},
\end{aligned}
\]
where the last inequality follows from \eqref{eq:cz-radius-ratio}. Choose a minimizing constant $c$ in the definition of
$\widetilde E(u;x_0,R)$. By the fractional Poincar\'e inequality and H\"older's inequality, we have
\begin{align}\label{eq:cz-small-ball}
 \|u-c\|_{L^{q^*}(B_{r/2}(z))}
 &\le C r^t[u]_{W^{t,q^*}(B_{r/2}(z))}\nonumber\\
 &\quad+C r^{n/q^*}
 \left(\avgint_{B_{r/2}(z)} |u-c|^{p-1}\,\dd x\right)^{1/(p-1)}\nonumber\\
 &\le C \left[R^{n/q^*}\widetilde E(u;x_0,R)
     +R^t\|f\|_{L^q(B_R(x_0))}^{1/(p-1)}\right]
\end{align}
where in the last step we used \eqref{eq:cz-small-ball},
the inclusion $B_{r/2}(z)\subset B_R(x_0)$ and
\eqref{eq:cz-radius-ratio}.

Cover $B_{R/2}(x_0)$ by balls $B_{r/8}(z_i)$, with
$z_i\in B_{R/2}(x_0)$, $1\le i\le N$, and $N\le C(n)(R/r)^n$.
It follows that
\begin{equation}\label{eq:cz-cover-Lq}
 \|u-c\|_{L^{q^*}(B_{R/2}(x_0))}\le C R^{n/q^*}\widetilde E(u;x_0,R)
     +R^t\|f\|_{L^q(B_R(x_0))}^{1/(p-1)}.
\end{equation}
If $x\in B_{r/8}(z_i)$ and $|x-y|<r/8$, then
$x,y\in B_{r/2}(z_i)$. We split the fractional
seminorm into $|x-y|<r/8$ and $|x-y|\geq r/8$,
and using
\[
|u(x)-u(y)|^{q^*}
\leq 2^{q^*-1}(|u(x)-c|^{q^*}+|u(y)-c|^{q^*})
\]
for $|x-y|\geq r/8$, we obtain
\begin{align}\label{semi norm est in ball}
 [u]_{W^{t,q^*}(B_{R/2}(x_0))}
 &\leq C\left(\sum_{i=1}^N
 [u]_{W^{t,q^*}(B_{r/2}(z_i))}^{q^*}\right)^{1/q^*}
 +C r^{-t}\|u-c\|_{L^{q^*}(B_{R/2}(x_0))}\nonumber\\
 &\leq C\left[R^{n/q^*-t}\widetilde E(u;x_0,R)
 +\|f\|_{L^q(B_R(x_0))}^{1/(p-1)}\right],
\end{align}
where the last inequality follows from
\eqref{eq:cz-small-ball}, \eqref{eq:cz-cover-Lq},
and the bounds for $N$ and $R/r$ using
\eqref{eq:cz-radius-ratio}.
This proves \eqref{eq:cz-estimate} with the stated dependencies of the
constant. The implication \eqref{eq:cz-implication} follows from \eqref{semi norm est in ball}, completing the proof of Theorem~\ref{thm:CZ}.

\end{proof}
\section{H\"older continuity}\label{sec:holder}

Nguyen, Ok and Song \cite[Corollary 1.4]{NOS} proved, for general measurable kernels satisfying the ellipticity assumptions, that
\[
 f\in L^{\frac{n}{sp-\alpha(p-1)},\infty}_{\rm loc}(\Omega)
 \quad\Longrightarrow\quad
 u\in C^\alpha_{\rm loc}(\Omega)
\]
whenever $0<\alpha<\alpha_0$, where $\alpha_0=\alpha_0(n,s,p,\Lambda)$ is the H\"older exponent available for the corresponding homogeneous equation with merely measurable coefficients. Under the small-BMO assumption, the higher H\"older
regularity for the frozen equation in Lemma~\ref{prop:holder-frozen}
allows us to establish the excess decay estimate in
Lemma~\ref{lem:excess-decay} for every
\[
0<t_0<\min\left\{\frac{sp}{p-1},1\right\}.
\]
Consequently, Theorem~\ref{thm:modified-pointwise} yields the following H\"older
regularity result in the full range
$0<\alpha<\min\{sp/(p-1),1\}$.

\begin{theorem}[Fine H\"older regularity]\label{thm:Holder}
Let $n\ge2$ and $\Omega\subset\R^n$ be a bounded domain, $s\in(0,1)$, $p\in(1,2)$, $R_0>0$ and $\Lambda\ge1$. In addition, let $f$ be as in Definition~\ref{def:weak-solutions} and fix
\begin{equation*}\label{eq:holder-alpha}
 \alpha\in\left(0,\min\left\{\frac{sp}{p-1},1\right\}\right)\tm{.}
\end{equation*}
There exists $\delta=\delta(n,s,p,\Lambda,\alpha)>0$ such that if $A\in\cL_0(\Lambda)$ is $(\delta,R_0)$-BMO in $\Omega$, then for any weak solution $u\in W^{s,p}(\Omega)\cap L^{p-1}_{sp}(\R^n)$ of \eqref{eq:equation},
\begin{equation}\label{eq:holder-implication}
 f\in L_{\rm loc}^{\frac{n}{sp-\alpha(p-1)},\infty}(\Omega)
 \quad\Longrightarrow\quad
 u\in C^\alpha_{\rm loc}(\Omega).
\end{equation}
Moreover, for any $R>0$ and $x_0\in\Omega$ such that $B_R(x_0)\subset\Omega$,
\begin{equation}\label{eq:holder-estimate}
 [u]_{C^\alpha(B_{R/2}(x_0))}
 \le C\left(
 R^{-\alpha}\widetilde E(u;x_0,R)
 +\|f\|_{L^{\frac{n}{sp-\alpha(p-1)},\infty}(B_R(x_0))}^{1/(p-1)}
 \right),
\end{equation}
where $C$ depends only on $n,s,p,\Lambda,\alpha,R_0$ and $\max\{\operatorname{diam}(\Omega),1\}$.
\end{theorem}

\begin{proof}
Set
\[
 \beta:=sp-\alpha(p-1)\in(0,n)
\]
and first consider the normalized situation in $B_1$, with $A$ $(\delta,1/4)$-BMO in $B_1$. Extend $f$ by zero outside $B_1$. For $x\in B_{3/4}$, Theorem~\ref{thm:modified-pointwise}, applied with radius $1/4$ and $t=\alpha$, together with \eqref{eq:change-of-center}, yields
\begin{equation*}\label{eq:holder-G}
 G_\alpha(x):=\widetilde{\N}^{\#}_{1/4,\alpha}(u)(x)
 \le C\left[
 \widetilde E(u;0,1)+\M_\beta(f)(x)^{1/(p-1)}
 \right].
\end{equation*}
Using Proposition~\ref{prop:maximal-endpoint}, we get
\begin{equation}\label{eq:holder-G-infty}
 \|G_\alpha\|_{L^\infty(B_{3/4})}
 \le C\left[
 \widetilde E(u;0,1)
 +\|f\|_{L^{n/\beta,\infty}(B_1)}^{1/(p-1)}
 \right].
\end{equation}
By the nonlocal Campanato type estimate
\eqref{eq:modified-pointwise-difference} and the fact that
$G_\alpha\in L^\infty(B_{3/4})$, we obtain
\[
 |u(x)-u(y)|
 \leq C\|G_\alpha\|_{L^\infty(B_{3/4})}|x-y|^\alpha
\]
for almost every $x,y\in B_{1/2}$ with $|x-y|\leq 1/16$.
By a standard chain of balls argument, the preceding estimate
extends for almost every $x,y\in B_{1/2}$.
Consequently, using \eqref{eq:holder-G-infty}, we obtain
\begin{equation}\label{eq:holder-normalized}
 [u]_{C^\alpha(B_{1/2})}
 \le C\left[
 \widetilde E(u;0,1)
 +\|f\|_{L^{n/\beta,\infty}(B_1)}^{1/(p-1)}
 \right].
\end{equation}
For
\[
 u_R(x):=u(x_0+Rx),
 \qquad
 f_R(x):=R^{sp}f(x_0+Rx),
\]
a change of variables gives
\begin{align*}
 [u_R]_{C^\alpha(B_{1/2})}
 &=R^\alpha [u]_{C^\alpha(B_{R/2}(x_0))},\\
 \|f_R\|_{L^{n/\beta,\infty}(B_1)}^{1/(p-1)}
 &=R^\alpha
 \|f\|_{L^{n/\beta,\infty}(B_R(x_0))}^{1/(p-1)}.
\end{align*}
For $B_R(x_0)\subset\Omega$, set $r:=\min\{R/8,R_0\}$.
Use the rescaled \eqref{eq:holder-normalized} on each $B_r(z)$ with
$z\in B_{R/2}(x_0)$. Fix $z\in B_{R/2}(x_0)$. Rescaling \eqref{eq:holder-normalized}
on $B_r(z)$ gives
\begin{align*}
 [u]_{C^\alpha(B_{r/2}(z))}
 &\le C\left[
 r^{-\alpha}\widetilde E(u;z,r)
 +\|f\|_{L^{n/\beta,\infty}(B_r(z))}^{1/(p-1)}
 \right]\\
 &\le C\left[
 R^{-\alpha}\left(\frac Rr\right)^{\alpha+n/(p-1)}
 \widetilde E(u;x_0,R)
 +\|f\|_{L^{n/\beta,\infty}(B_R(x_0))}^{1/(p-1)}
 \right].
\end{align*}
where we used Lemma~\ref{lem:change-of-center} and the inclusion $B_r(z)\subset B_R(x_0)$.

Choose a minimizing constant $c$ in the definition of
$\widetilde E(u;x_0,R)$. By the above H\"older estimate, we have
\begin{align*}
 \|u-c\|_{L^\infty(B_{r/2}(z))}
 &\leq Cr^\alpha[u]_{C^\alpha(B_{r/2}(z))}
 +C\left(\avgint_{B_{r/2}(z)}
 |u-c|^{p-1}\,\dd x\right)^{1/(p-1)}\\
 &\leq C\left[\widetilde E(u;x_0,R)
 +R^\alpha\|f\|_{L^{n/\beta,\infty}(B_R(x_0))}^{1/(p-1)}
 \right],
\end{align*}
where we used the inclusion $B_{r/2}(z)\subset B_R(x_0)$
and \eqref{eq:cz-radius-ratio}.

As in the proof of Theorem~\ref{thm:CZ}, cover
$B_{R/2}(x_0)$ by balls $B_{r/8}(z_i)$, with
$z_i\in B_{R/2}(x_0)$, $1\leq i\leq N$. It follows that
\[
 \|u-c\|_{L^\infty(B_{R/2}(x_0))}
 \leq C\left[\widetilde E(u;x_0,R)
 +R^\alpha\|f\|_{L^{n/\beta,\infty}(B_R(x_0))}^{1/(p-1)}
 \right].
\]
If $x\in B_{r/8}(z_i)$ and $|x-y|<r/8$, then
$x,y\in B_{r/2}(z_i)$. For $|x-y|\geq r/8$, we use
$|u(x)-u(y)|\leq |u(x)-c|+|u(y)-c|$.
Consequently,
\begin{align*}
 [u]_{C^\alpha(B_{R/2}(x_0))}
 &\leq C\max_{1\leq i\leq N}
 [u]_{C^\alpha(B_{r/2}(z_i))}
 +Cr^{-\alpha}
 \|u-c\|_{L^\infty(B_{R/2}(x_0))}\\
 &\leq C\left[R^{-\alpha}\widetilde E(u;x_0,R)
 +\|f\|_{L^{n/\beta,\infty}(B_R(x_0))}^{1/(p-1)}
 \right],
\end{align*}
where the last inequality follows from the previous
estimates and \eqref{eq:cz-radius-ratio}.
This proves \eqref{eq:holder-estimate}, and hence the implication
\eqref{eq:holder-implication} follows. This completes the proof.
\end{proof}

\subsection*{Acknowledgments and AI declaration}
The research of A. Sen is supported by the research fellowship from the Alexander von Humboldt Foundation, Germany. F. Sk was partially supported by the Industrial Consultancy and Sponsored Research (IC \& SR), IIT Madras for the New Faculty Initiation Grant RF25261620MANFIG009293.

This project began approximately two years ago when F. Sk was a Humboldt postdoctoral fellow at Carl von Ossietzky Universit\"{a}t Oldenburg, Germany, with the aim of
extending the fractional Calder\'on--Zygmund theory of Diening and Nowak to the subquadratic regime. Although we had obtained some preliminary results, the lack of a suitable higher integrability estimate for homogeneous equations in the singular case remained an obstacle to completing the project. The recent work of Lee and Song provided the missing ingredient and enabled us to pursue our original approach. The present work subsequently developed through further mathematical discussions between the authors.

ChatGPT (OpenAI) was used to assist with literature searches and to improve the exposition of the manuscript.

\bigskip
\noindent\textbf{Conflict of interest.} On behalf of all authors, the corresponding author states that there is no conflict of interest.

\bigskip
\noindent\textbf{Data availability.} This manuscript does not have associated data.

\end{document}